\documentclass[12pt,reqno,letterpaper]{amsart}
\usepackage{amsmath,amssymb,mathtools,microtype,xcolor}
\usepackage[letterpaper,left=1.22in,right=1.22in,top=1.05in,bottom=1.04in,footskip=31pt]{geometry}
\definecolor{paperblue}{RGB}{28,63,112}
\definecolor{papergreen}{RGB}{0,93,84}
\usepackage[colorlinks=true,linkcolor=paperblue,citecolor=papergreen,
urlcolor=paperblue,bookmarksnumbered=true,bookmarksdepth=2]{hyperref}
\hypersetup{pdftitle={Sharp weak endpoint estimates for rough Marcinkiewicz integrals on product spaces},
pdfauthor={Jiecheng Chen, Dashan Fan, Weitao Hu, Yuhe Yang},
pdfkeywords={Marcinkiewicz integrals, product spaces, rough kernels, limiting weak type}}
\allowdisplaybreaks[2]
\newtheorem{theorem}{Theorem}[section]
\newtheorem{lemma}[theorem]{Lemma}
\newtheorem{proposition}[theorem]{Proposition}
\numberwithin{equation}{section}
\newcommand{\R}{\mathbb R}
\newcommand{\Z}{\mathbb Z}
\newcommand{\sph}{\mathbb S}
\newcommand{\ii}{\mathbf 1}
\newcommand{\av}{\operatorname{avg}}
\newcommand{\eps}{\varepsilon}

\newcommand{\area}{\kappa_{n,m}}
\newcommand{\PP}{\mathbb S^{n-1}\times\mathbb S^{m-1}}
\newcommand{\XX}{\mathbb R^n\times\mathbb R^m}

\newcommand{\sinc}{\operatorname{sinc}}
\newcommand{\Dlevel}{D_{\Omega,f}}
\newcommand{\BB}{\mathbb B}
\newcommand{\olnorm}[1]{\|#1\|_{L\log L}}
\begin{document}
\thispagestyle{plain}
\begin{center}
{\LARGE Sharp Weak Endpoint Estimates for Rough\\[3pt]
Marcinkiewicz Integrals on Product Spaces\par}
\medskip
{\large Jiecheng Chen, Dashan Fan, Weitao Hu, and Yuhe Yang\par}
\medskip
{\small
School of Mathematical Sciences, Zhejiang Normal University,\\
Jinhua 321004, Zhejiang, China\par
\medskip
\begin{tabular}{@{}l@{\enspace}l@{\qquad}l@{\enspace}l@{}}
  J.~Chen & \href{mailto:jcchen@zjnu.edu.cn}{jcchen@zjnu.edu.cn} &
  D.~Fan & \href{mailto:fandashan2@zjnu.edu.cn}{fandashan2@zjnu.edu.cn}\\
  W.~Hu & \href{mailto:huweitao@zjnu.edu.cn}{huweitao@zjnu.edu.cn} &
  Y.~Yang & \href{mailto:yangyh927@163.com}{yangyh927@163.com}
\end{tabular}\par}
\end{center}
\vspace{5pt}
\begingroup
\setlength{\abovedisplayskip}{4pt plus 2pt minus 1pt}
\setlength{\belowdisplayskip}{4pt plus 2pt minus 1pt}
\noindent\textbf{Abstract.}
We prove a global weak $L\log L$ estimate for the Marcinkiewicz integral
on $\XX$, $n,m\ge2$, assuming separate cancellation and
$\Omega\in L\log L(\PP)$. An exact limiting formula rules out
weak type $(1,1)$ for every nonzero kernel. Both logarithmic conditions
are sharp in the scale of Young functions.



\section{Introduction}\label{intro}
\subsection{Singular integrals and square functions in one parameter}
A central question for homogeneous singular integrals is how far
angular integrability can replace smoothness.
Write $u'=u/|u|$ for $u\ne0$ and let
$d\sigma_d$ be probability surface measure on $\sph^{d-1}$.
For $d\ge2$ and a mean-zero $\omega\in L^1(\sph^{d-1})$,
the homogeneous Calder\'on--Zygmund singular integral is
\[
 T^{(d)}_\omega f(x)
 =\text{p.v.}\,\int_{\R^d}
     \frac{\omega(u')}{|u|^d}\,f(x-u)\,du .
\]
Calder\'on and Zygmund \cite{CZ52,CZ56} proved that
$T^{(d)}_\omega$ is bounded on $L^p(\R^d)$ for $1<p<\infty$
when $\omega\in L\log L(\sph^{d-1})$.
Connett \cite{Connett} and Ricci and Weiss \cite{RW} obtained
the same range for $\omega\in H^1(\sph^{d-1})$.

At $p=1$ the two hypotheses lead to different conclusions.
Following Christ \cite{Christ}, Hofmann \cite{Hof} and Christ
and Rubio de Francia \cite{CR}, Seeger \cite{See} proved weak
type $(1,1)$ for $T^{(d)}_\omega$ under the $L\log L$ condition
in all dimensions. Lai \cite{Lai} proved the corresponding
maximal estimate. Lai and Mi \cite{LM} constructed mean-zero
$H^1$ kernels for which both bounds fail in every $d\ge2$.

The square function considered here has its origin in the work of
Marcinkiewicz \cite{Marc}. Stein \cite{Stein} introduced the
higher-dimensional operator
\[
 \mu^{(d)}_\omega f(x)
 =\left(\int_0^\infty
   \left|\frac1t\int_{|u|\le t}\frac{\omega(u')}{|u|^{d-1}}
                  f(x-u)\,du\right|^2\frac{dt}{t}\right)^{1/2}.
\]
For Lipschitz angular functions of positive order, Stein proved weak
type $(1,1)$ and strong type $(p,p)$ for $1<p\le2$. The
Hilbert-space-valued convolution theory of Benedek, Calder\'on and
Panzone \cite{BCP} provides a general setting for such square functions.

The strong theory for rough Marcinkiewicz integrals exhibits a
different logarithmic exponent. Walsh \cite{Walsh} obtained the $L^2$
bound for $\omega\in L(\log L)^{1/2}$ and showed that the power
$1/2$ is sharp. Al-Salman, Al-Qassem, Cheng and Pan \cite{SACP}
proved the full range $1<p<\infty$ under this condition. Ding, Fan
and Pan \cite{DFP} established the same range for mean-zero spherical
$H^1$ kernels. At $p=1$, Fan and Sato \cite{FanSato} proved the weak
$(1,1)$ estimate under the $L\log L$ condition.

Recent work clarifies the role of dimension in this last problem.
In the plane, J.~Chen, Y.~Chen, Fan and Ji \cite[Theorems~1.1 and~1.2]{CCFJ}
proved weak type $(1,1)$ under either the $H^1$ or the $L(\log L)^{1/2}$
condition. In dimensions $d\ge3$, J.~Chen, Fan, Sun and Zheng
\cite{CFSZ} showed that the $H^1$ assertion fails. They also obtained
distributional estimates with input growth $L(\log L)^{2(1-\alpha)}$
for kernels in $L(\log L)^\alpha$, $1/2\le\alpha\le1$.
These results concern one dilation parameter. For two parameters
one must also determine the appropriate growth in the input.

\subsection{Rough kernels on product spaces}
Let $n,m\ge2$, let $d\sigma=d\sigma_n\,d\sigma_m$, and let
$\Omega\in L^1(\PP)$. Throughout the paper the cancellation
hypothesis is
\begin{equation}\label{can}
 \begin{aligned}
 \int_{\sph^{n-1}}\Omega(\theta,\phi)\,d\sigma_n(\theta)&=0
       &&\text{for a.e. }\phi\in\sph^{m-1},\\
 \int_{\sph^{m-1}}\Omega(\theta,\phi)\,d\sigma_m(\phi)&=0
       &&\text{for a.e. }\theta\in\sph^{n-1}.
 \end{aligned}
\end{equation}
The product singular integral is
\[
 T_\Omega f(x,y)
 =\text{p.v.}\,\iint_{\XX}
 \frac{\Omega(u',v')}{|u|^n|v|^m}\,f(x-u,y-v)\,du\,dv .
\]
Here the principal value is taken over $|u|>\eps$, $|v|>\delta$
as $\eps,\delta\to0^+$ independently. We write $T_\Omega^*$ for
the supremum of the absolute values of these integrals over
all $\eps,\delta>0$.
With the normalization of \cite[(1.4)--(1.5)]{CFHW}, set
\begin{align}
 F^\Omega_{t,s} f(x,y)
 &=\frac1{ts}\iint_{\substack{|u|\le t\\|v|\le s}}
    \frac{\Omega(u',v')}{|u|^{n-1}|v|^{m-1}}
          f(x-u,y-v)\,du\,dv,\label{Fdef}\\
 \mu_\Omega f(x,y)
 &=\left(\int_0^\infty\!\!\int_0^\infty
       |F^\Omega_{t,s} f(x,y)|^2\,\frac{dt\,ds}{ts}\right)^{1/2}.
                                                        \label{mudef}
\end{align}
Both radii in \eqref{mudef} are free. The angular hypothesis is
joint throughout, so $\Omega$ need not factor into a function of
$\theta$ and a function of $\phi$.

The theory of product singular integrals developed from the study
of the double Hilbert transform by C.~Fefferman \cite{CF} and the
work of R.~Fefferman and Stein \cite{FS} and Journ\'e \cite{Journe}.
For rough homogeneous kernels, Duoandikoetxea \cite[Corollary~1]{Duo}
proved $L^p$ boundedness of $T_\Omega$, $1<p<\infty$, for
$\Omega\in L^q(\PP)$ with $q>1$. G.~Hu, Ma and Sun \cite{HMS}
and J.~Chen \cite{Chen} obtained the full range for
$\Omega\in L(\log L)^2(\PP)$. Al-Salman, Al-Qassem and Pan
\cite{AAP} treated $T_\Omega$ and $T_\Omega^*$ under the latter
condition.

For the product Marcinkiewicz integral, earlier results include
those of J.~Chen, Ding and Fan \cite{CDF} and J.~Chen, Fan and Ying
\cite{CFY1,CFY2}. Choi \cite{Choi} proved the $L^2$ bound with
$\Omega\in L\log L(\PP)$. Ding \cite{Ding} conjectured the
corresponding result for every $1<p<\infty$.
Al-Qassem, Al-Salman, Cheng and Pan \cite[Theorem~2]{ASCP}
proved this conjecture. In particular, their logarithmic exponent
for $\mu_\Omega$ is one, compared with two for $T_\Omega$.

More recently, J.~Chen, Fan, W.~Hu and Wang
\cite[Theorems~1.1 and~1.2]{CFHW} proved that the single hypothesis
$\Omega\in H^1(\PP)$, together with \eqref{can}, gives
\[
 \|T_\Omega f\|_p+\|T_\Omega^*f\|_p+\|\mu_\Omega f\|_p
 \lesssim_{n,m,p}\|\Omega\|_{H^1(\PP)}\|f\|_p,
 \qquad 1<p<\infty .
\]
Here $H^1$ is the product Hardy space defined by the two-parameter
Poisson maximal function on the spheres \cite[(1.7)]{CFHW}.
Their argument uses restricted Riesz transforms and rotations, with
additional estimates for the radial profiles arising in the square
function. These strong bounds leave open the form of a distribution
estimate at $p=1$.

\subsection{The global endpoint question}
The input logarithm already appears in the differentiation theorem
of Jessen, Marcinkiewicz and Zygmund \cite{JMZ}. For a product
kernel, the variables $a=|x|^n$ and $b=|y|^m$ explain its origin.
For $T>1$,
\[
 |\{(a,b)\in(1,\infty)^2:ab<T\}|
 =\int_1^T (T/a-1)\,da=T\log T-T+1.
\]

For regular product kernels, R.~Fefferman and Stein \cite{FS}
and R.~Fefferman \cite{RF} obtained local weak $L\log L$ estimates.
The global formulation has the level $\lambda$ inside the logarithm.
Cowling, Lee, Li and Pipher \cite{CLLP} proved global endpoint
bounds for square functions and singular integrals on products of
two stratified Lie groups. For related results in the flag setting
see Han, Lee, Li and Wick \cite{HLLW}. Li, Liang, Wick and Wu
\cite{LLWW} obtained a global $L\log L$ distribution inequality
for Journ\'e-type operators on products of two spaces of homogeneous
type. An angular function satisfying only an Orlicz condition need
not have the kernel regularity required by that theory.

For rough homogeneous product kernels, S.~He and W.~Hu
\cite[Theorem~1.1]{HH} proved in an unpublished manuscript that
if \eqref{can} holds and $\Omega\in L(\log L)^2(\PP)$, then
\[
 |\{|T_\Omega f|>\lambda\}|
 \le |\{T_\Omega^*f>\lambda\}|
 \lesssim_{n,m}\int_{\R^{n+m}}
      \Phi\!\left(\frac{B_2|f|}{\lambda}\right),
 \qquad \lambda>0 ,
\]
where $\Phi(u)=u(1+\log^+u)$, $\Phi(0)=0$, and $B_2$ is the
Luxemburg norm for $u(1+\log^+u)^2$ on the product of spheres.
They also proved almost everywhere convergence as the two truncation
parameters tend independently to zero.

Thus $L(\log L)^2$ suffices for $T_\Omega$ both in the strong
$L^p$ theory \cite{AAP,Chen,HMS} and at the endpoint.
For $\mu_\Omega$ the radii still vary independently, but the
singularity is weaker. In polar coordinates the radial factors are
\[
 T_\Omega:\ \frac{dr\,d\rho}{r\rho},
 \qquad
 F^\Omega_{t,s}:\ \frac{dr\,d\rho}{ts}
       \quad (0<r<t,\ 0<\rho<s).
\]
The strong $L^p$ theorem of Al-Qassem, Al-Salman, Cheng and Pan
\cite[Theorem~2]{ASCP} suggests that one angular logarithm may
suffice for $\mu_\Omega$ at $p=1$. Theorem~\ref{endpoint} confirms
this with the same input growth $\Phi$ as in the estimate of
He and Hu.

\subsection{Main results}
All logarithms are natural unless otherwise indicated. We write
$\log^+t=\max\{0,\log t\}$ for $t>0$ and $\log^+0=0$. Set
\[
 \begin{aligned}
 &B=\olnorm{\Omega}
   =\inf\left\{b>0:\int_{\PP}\Phi(|\Omega|/b)\,d\sigma\le1\right\},\\[3pt]
 &\Dlevel(\lambda)=|\{(x,y)\in\XX:\mu_\Omega f(x,y)>\lambda\}|.
 \end{aligned}
\]
On Euclidean space, $f\in L\log L$ means $\int\Phi(|f|)<\infty$.
By a weak $L\log L$ estimate we mean the following global
distribution inequality.

\endgroup
\newpage
\pdfbookmark[2]{Theorem 1.1. Global endpoint estimate}{bmain}
\begin{theorem}[Global endpoint estimate]\label{endpoint}
Let $n,m\ge2$. Suppose that
$\Omega\in L\log L(\PP)$ satisfies \eqref{can}.
For all $f\in L\log L(\XX)$ and all $\lambda>0$,
\begin{equation}\label{original}
 \Dlevel(\lambda)
 \le C_{n,m}\iint_{\XX}
     \frac{B|f(x,y)|}{\lambda}
      \left(1+\log^+\frac{B|f(x,y)|}{\lambda}\right)\,dx\,dy .
\end{equation}
\end{theorem}

The placement of $\lambda$ inside the logarithm is essential.
In particular, \eqref{original} does not assert that each output is
a weak $L^1$ function. To quantify this distinction, write $\area=|\sph^{n-1}|\,|\sph^{m-1}|$, the
product of the ordinary surface areas. Limiting weak-type estimates
for homogeneous singular integrals were studied by Janakiraman
\cite{Jan} and Ding and Lai \cite{DL}. Qin, Wu, Xue, Yang and Zhang
\cite{QWXYZ} treated rough operators including the one-parameter
Marcinkiewicz integral. In the product setting the factor
$\lambda/\log(1/\lambda)$ also appears for the planar strong maximal
function \cite{QWXstrong} and in the distribution formulas for
rough singular integrals in \cite{HH}.

\pdfbookmark[2]{Theorem 1.2. Limiting distribution and failure of weak type (1,1)}{blimit}
\begin{theorem}[Limiting distribution and failure of weak type $(1,1)$]\label{limit}
Under the hypotheses of Theorem~\ref{endpoint},
\begin{equation}\label{exact}
 \lim_{\lambda\to0^+}
 \frac{\lambda\,\Dlevel(\lambda)}{\log(1/\lambda)}
 = \frac{\area}{2nm}
   \left(\int_{\PP}|\Omega|\,d\sigma\right)
   \left|\int_{\XX} f(x,y)\,dx\,dy\right|.
\end{equation}
In particular, whenever $\Omega$ is nonzero, $\mu_\Omega$ fails
to map $L^1(\XX)$ to $L^{1,\infty}(\XX)$ boundedly.
For each such nonzero $\Omega$ and every finite Young function
$\Psi$ such that
$\Psi(u)=o(u\log u)$ as $u\to\infty$, there are no positive
constants $C,A$ for which
\[
 \Dlevel(\lambda)\le C\int_{\R^{n+m}}\Psi(A|f|/\lambda)
 \quad\text{for all } f\in C_c^\infty(\R^{n+m}),\ \lambda>0.
\]
\end{theorem}

The formula contains the modulus of the integral of $f$.
In particular the leading term vanishes for signed data of integral
zero. For a smooth nonnegative input of mass one it is strictly
positive for every nonzero kernel. This explains why the logarithm
must depend on the ratio $|f|/\lambda$ even for bounded inputs.

The next result concerns the angular variable. A finite Young function here is a nondecreasing convex function
on $[0,\infty)$ with finite values, vanishing at zero and tending
to infinity.
The strong $L^2$ obstruction below the power one is discussed
in \cite[pp.~227--228]{ASCP}, following Walsh \cite{Walsh}.
We give a direct test of the distribution inequality that allows
arbitrary smaller Young growth.

\pdfbookmark[2]{Theorem 1.3. Sharpness of the angular condition}{bangular}
\begin{theorem}[Sharpness of the angular condition]\label{angularsharp}
Let $n,m\ge2$. For every finite Young function $\Psi$ satisfying
$\Psi(u)=o(u\log u)$ as $u\to\infty$, there exists a real-valued
kernel $\Omega=\Omega_\Psi$ on $\PP$, depending on $\Psi$,
for which the following four properties hold simultaneously.
\begin{enumerate}
\renewcommand{\labelenumi}{\textup{(\roman{enumi})}}
\setlength{\itemsep}{3pt}
\item $\Omega$ satisfies the separate cancellation conditions \eqref{can}.
\item $\displaystyle\int_{\PP}\Psi(|\Omega|)\,d\sigma<\infty$,
      yet $\Omega\notin L\log L(\PP)$.
\item $\Omega\in L(\log L)^\alpha(\PP)$ for every $0\le\alpha<1$.
\item For every $C>0$ and $A>0$, there exist
      $f\in C_c^\infty(\R^{n+m})$ and $\lambda>0$ such that
\begin{equation}\label{weaker}
 \Dlevel(\lambda)> C\iint_{\XX}
     \Phi\!\left(\frac{A|f(x,y)|}{\lambda}\right)\,dx\,dy .
\end{equation}
\end{enumerate}
\end{theorem}

\subsection{Main ideas of the proof}
On a block of $k$ annuli in each variable, the square norm of
$k^2$ entries of size one is $k$. This observation suggests how
one logarithm of the angular size can account for both parameters.
To use it, we must sum the block estimates over all positions and
eccentricities of the underlying rectangles.
There are two difficulties. A large average on a thin rectangle
may be due almost entirely to one marginal. Moreover, two angular
approximations to the same directional average may use spatial
grids with very different orientations. We describe how the proof
handles each difficulty.

\smallskip
\noindent\emph{Rectangular averages.}
We split the angular kernel according to dyadic values $k$ of its
logarithmic size. On a block of $k$ annuli in each parameter we
compare four averages of $F=1+f$ for a nonnegative input. Denote
the joint fine average by $a$, the two marginal averages by $b,c$,
and the parent average by $d$. The mixed entropy increment
controls the discrepancy between $a$ and $bc/d$. Separate
cancellation, however, produces $a-b-c+d$. We recover this
additive difference by using the entropy increments of both $F$
and $F+1$. The identity in Lemma~\ref{energy} makes the two
estimates telescope over rectangles.

We retain the actual two radii when taking the coarse marginal
averages. This permits a single exceptional set for all angular
layers. Fixed-scale cancellation, in both variables or in just
one, then removes the fine differences. The remaining terms have
a large marginal in one variable and a large ratio of two averages
in the other. This is the reduction in Sections~2--9.

\smallskip
\noindent\emph{Different angular resolutions.}
Sections~10--13 approximate the directional averages by convolution
kernels supported on nested convex bodies. The angular partition
controls the mass of the cells cut by an affine hyperplane.
Consequently the smoothing error is small in $L^2$ even when the
angular mass is concentrated in a thin set. After two projections
in the output variable, the difficult terms correspond to rapid
increases of spatial averages measured in grids adapted to these
convex bodies.

In Section~\ref{pack} we fix a direction and associate an interval
on the logarithmic density axis to each such increase. Two
intersecting intervals must come from nearby generations, apart
from a set of exponentially small mass. Lemma~\ref{packlemma}
quantifies this observation without assuming monotonicity of the
averages. The weights in \eqref{weights} depend on the entire
sequence of bodies in the fixed direction. Their sum is uniformly
bounded, and using reciprocal weights in the two factors of
Cauchy--Schwarz gives \eqref{mainpack} and \eqref{testpack}.
This completes the estimate in Section~\ref{finish}. Sections
\ref{limsec} and \ref{angsec} prove the two sharpness results.

\section{Annular decomposition and reduction to rectangles}\label{annuli}
\subsection{Normalization and angular layers}
We write $A\lesssim B$ for $A\le CB$ and $A\asymp B$ for
$A\lesssim B\lesssim A$. In the proof of Theorem~\ref{endpoint}
the constants depend only on the dimensions and on parameters
fixed in terms of them, unless indicated otherwise.
For a nonzero kernel, monotone convergence gives
$\int\Phi(|\Omega|/B)\,d\sigma\le1$. Apply the normalized estimate
to the kernel $\Omega/B$ and the function $Bf/\lambda$.
We may therefore work with $B=\lambda=1$. The zero kernel
requires no argument.

It suffices first to treat nonnegative bounded compactly supported
$f$ at any fixed positive threshold, uniformly in its height and
support. The passage to general scalar functions is given at the
end of Section~\ref{finish}. Put
\[
 F=1+f,\qquad \mathcal M=\int_{\R^{n+m}}\Phi(f).
\]
The shift keeps all density ratios well defined. Separate
cancellation removes the constant from the original averages.

For $k=1,2,4,8,\ldots$ let $Y_k$ be the restriction of $\Omega$ to
$2^{k/2}<|\Omega|\le2^k$, taking all $|\Omega|\le2$ in $Y_1$.
Here $k$ is dyadic in the logarithmic size, so only a bounded
number of layers can meet any fixed range $[2^a,2^{2a}]$, $a\ge1$.
With $P_\theta,P_\phi$ the two angular expectations, put
\[
 c_k=\|Y_k\|_1+2^{-k},\quad W_k=c_k^{-1}(I-P_\theta)(I-P_\phi)Y_k,
 \qquad \beta_k=kc_k.
\]
The identity $(I-P_\theta)(I-P_\phi)\Omega=\Omega$ yields
$\Omega=\sum_k c_k W_k$ in $L^1$. For $k>1$ we have
$k\lesssim \log^+|\Omega|$ on the support of $Y_k$, while the
added masses satisfy $\sum_k k2^{-k}<\infty$. Thus
$\sum_k\beta_k\lesssim1$. In addition,
$\|W_k\|_1\le4$, $\|W_k\|_\infty\le2^{4k}$, and each $W_k$ has
separate cancellation.

\subsection{The annular square function}
A ball average includes every smaller radial scale. Splitting
each ball into annuli turns this dependence into a geometric
sum of shifts of the scale indices. The square norm is invariant
under those shifts. We can thus keep the two annular radii
independent throughout the stopping argument.

We index annuli by increasing resolution and put
\[
 D^\theta_{l,u}g(x)=\frac{1}{2^{-l}u}
       \int_{2^{-l-1}u}^{2^{-l}u}g(x-\rho\theta)\,d\rho,\qquad 1\le u<2.
\]
For $l,r\in\Z$ and $1\le u,v<2$ define
\[
 T^k_{l,r} f(x,y)
 =\int_{\PP}W_k(\theta,\phi)
      D_{l,u}^{\theta,x}D_{r,v}^{\phi,y}f(x,y)\,d\sigma(\theta,\phi).
\]
We suppress $u,v$ in the notation for this operator. Its positive
version $P^k_{l,r}$ uses $|W_k|$. Write $\mathcal S$ for the
Hilbert space of arrays with norm
\[
 \|z\|_{\mathcal S}^2
  =\sum_{l,r\in\Z}\int_1^2\!\int_1^2
            |z_{l,r,u,v}|^2\,\frac{du\,dv}{uv}.
\]
The normalized annular array is
\[
 {\mathcal T}f=\left(\sum_k\frac{\beta_k}{k} T^k_{l,r}f\right)_{l,r,u,v}.
\]
All bounds below are uniform for finite ranges of blocks and annuli.
For full arrays,
\begin{equation}\label{compare}
 \mu_\Omega f\le4\kappa\|{\mathcal T}f\|_{\mathcal S},
 \qquad
 \|{\mathcal T}f\|_{\mathcal S}\le 4\mu_\Omega f/\kappa,\qquad
 \kappa=\area.
\end{equation}
In fact, writing $t=2^{-l}u$, $s=2^{-r}v$, the disjoint
annular decomposition of the two balls yields
\[
 F_{t,s}^\Omega f=\kappa\sum_{a,b\ge0}2^{-a-b}
                         (\mathcal T f)_{l+a,r+b,u,v}.
\]
Conversely, subtracting the inner balls gives
\[
 \kappa(\mathcal T f)_{l,r,u,v}
 = F^\Omega_{t,s}f-\tfrac12 F^\Omega_{t/2,s}f
   -\tfrac12 F^\Omega_{t,s/2}f+\tfrac14 F^\Omega_{t/2,s/2}f .
\]
Minkowski's inequality and invariance of the square norm under
shifts give \eqref{compare}. We use only the first bound.

\subsection{Choice of grids and rectangles}
Two different parent sizes will be used. A common parent for a
block permits entropy estimates to be summed over its $k^2$
annulus pairs. A parent matched to an individual radius permits
the sum in $k$ to be taken inside a single spatial average.
We choose the grids so that enlarging a radial segment preserves
both localizations.

Fix the angular layer $k$. Divide $l,r$ into intervals
$[p,p+k)$, $[q,q+k)$, where $p,q\in k\Z$. Work with coarse cubes
of sides $2^{5-p}$ and $2^{5-q}$ in fixed dyadic grids.
Use finitely many nested dyadic grids. In each coordinate take
the standard grid and the grid with endpoints
$2^{-a}(\Z+(-1)^a/3)$ at generation $a$.
In a given grid call an interval $Q$ of generation $l$ eligible
if its fifth ancestor $Q^{(5)}$ satisfies
\[
 \operatorname{dist}(Q,\partial Q^{(5)})>3\cdot 2^{-l}.
\]
At generation $l-5$ the two boundary sets are separated by at
least a third of the side length. In one grid the point is at
distance at least a sixth of the side from the boundary. Its
generation $l$ interval is then eligible since $2^5/6-1>3$.
Choose the first eligible grid in a fixed order at each point
and scale. These disjoint output masks are independent of $k,u,v$.
Once a nonnegative majorant is available, we may enlarge the
mask for a fixed grid to the union of all its eligible intervals.
This union is measurable at generation $l$ in that grid, as
required for the projections in Section~\ref{sec:env}.
Take independent choices in all coordinates, and use the
corresponding construction at $r$ in the second factor.
The translated balls of radii $3\cdot2^{-l},3\cdot2^{-r}$
then lie in the matched rectangle of generations $l-5,r-5$
and hence also in the ancestor $R=I\times J$ of generations
$p-5,q-5$.
Estimates are summed over the finite choices of grids. We can
therefore fix the two grids and restrict outputs to the indicated
parts of each parent.

Write $i=p-5$, $j=q-5$. Let $E_i^x,E_j^y$ denote dyadic conditional
expectations at sides $2^{-i},2^{-j}$. Use a large integer $K$ and
a small fixed $\eta>0$ chosen in Section~\ref{sec:tail}, and put
$L_s=2^sKk$ for integers $s\ge0$. On each parent use
\begin{align*}
 d&=E_i^x E_j^y F,\qquad
 a_s=E_{i+L_s}^x E_{j+L_s}^y F,\\
 b_s&=E_{i+L_s}^x E_j^y F,\qquad
 c_s'=E_i^x E_{j+L_s}^y F .
\end{align*}
The prime on $c_s'$ distinguishes it from the angular coefficient.
Write
\[
 U_s=a_s+b_s+c_s'+d,\qquad
 h=F-E_i^x F-E_j^y F+d,\qquad h_s=a_s-b_s-c_s'+d .
\]
All these quantities depend on the block pair. By cancellation
$T^k_{l,r} f=T^k_{l,r} h$ at the indicated outputs, and $h_s$ is
the joint fine average of $h$. Define the source stopping index
\[
 \tau=\begin{cases}
 0 &\text{if } \max(b_0,c_0')>2^{\eta L_0/4}
                \text{ or }a_0>2^{\eta L_0/2},\\
 \min\{s\ge1:U_s>2^{\eta L_s}\}&\text{otherwise},
 \end{cases}
\]
taking the value $\infty$ when the set is empty. Define
\[
 B_s=\max(b_s,c_s'),\qquad
 N_s=\{B_s>64\}.
\]
For the coarsest approximation also use the marginal averages at
the individual annulus scales. More precisely, put
\begin{align*}
 \tilde b&= E_{i+L_0}^x E_{r-5}^y F,&
 \tilde c&= E_{l-5}^x E_{j+L_0}^y F,&
 \tilde d&= E_{l-5}^x E_{r-5}^y F,\\
 \tilde B&=\max(\tilde b,\tilde c),&
 \tilde h&=a_0-\tilde b-\tilde c+\tilde d .
\end{align*}

The exceptional set $\mathcal E$ is specified in
Section~\ref{sec:base}. Its measure is $O(\mathcal M)$.
The remaining array will involve only the initial block, and
no infinite sum of finer scales.

For $X,Y>0$ put
\[
 J(X,Y)=\ii_{\{X>16Y\}},\qquad
 L=L_0,\quad H_k=2^{\eta L/4}.
\]
\subsection{The remaining terms}
We will estimate the array outside $\mathcal E$ in two stages.
The first uses signed averages and the two cancellations. Only
the terms with a large ratio between fine and coarse averages
will require a separate positive estimate in Section~\ref{sec:vcform}.
With the integer $A$ chosen in Section~\ref{sec:later}, set
\[
 (X_1,Y_1)=(E_{j+AL}^y F,E_{r-5}^y F),\qquad
 (X_2,Y_2)=(a_0,\tilde b),
\]
\[
 B^x_{l,r}=\ii_{\{b_0>H_k\}}
 \left[(X_1-Y_1)J(X_1,Y_1)
        -(X_2-Y_2)J(X_2,Y_2)\right].
\]
The superscript $x$ designates the dominant marginal. Define
$B^y_{l,r}$ by interchanging $x,y$ and all their corresponding
indices. In particular its two pairs are
$(E^x_{i+AL}F,E^x_{l-5}F)$ and $(a_0,\tilde c)$.

Form $\mathcal R f$ by replacing the input of each $T^k_{l,r}$
in $\mathcal T$ by
\begin{equation}\label{remainder}
 \tilde h\,\ii_{N_0}J(a_0,\tilde B)+B^x_{l,r}+B^y_{l,r}.
\end{equation}
All indicators act at the source, before convolution. The choice
of grids acts at the output. Set the array to zero on $\mathcal E$.

\begin{theorem}[Reduction]\label{main}
For all $t>0$, uniformly over finite angular and annular ranges,
\[
 |\{(x,y)\notin\mathcal E:
    \|\mathcal T f-\mathcal R f\|_{\mathcal S}>t\}|
 \lesssim_t\mathcal M.
\]
Consequently the additional bound needed in this decomposition is
\begin{equation}\label{goalres}
 |\{\|\mathcal R f\|_{\mathcal S}>t\}|\lesssim_t\mathcal M .
\end{equation}
\end{theorem}

The three terms in \eqref{remainder} come from two steps.
The first occurs when replacing $h$ by its initial fine average
$h_0$ and then matching the two marginals to the radii. The other
two occur in recovering $h-h_0$ on the initial marginal stops.
At a later stop we can use the preceding scale to control the
size of a difference. The initial stop has no such predecessor.

We prove the reduction in Sections~3--8. The estimate for a positive majorant
in Sections~9--15 proves \eqref{goalres}. In obtaining \eqref{goalres} we can work with positive kernels
because the first term of \eqref{remainder} has a large block
marginal, and both terms
of each $B^x$ or $B^y$ difference have an even larger marginal
threshold. These facts will give disjointness in one variable.

\section{Entropy on two grids}
We give the estimates needed for all the terms outside
\eqref{remainder}. The two choices of shift in the entropy below are useful
even when both marginal averages are small. All sums over $i,j$
use the progression of step $k$ specified in Section~2.

Call a parent admissible if every one of its product ancestors,
including itself and the ancestors obtained by changing just one
factor, has average of $F$ at most two. The symbol $\int_*$ restricts
integration to admissible parents for each pair of indices.
Fix $s$ and write $L=L_s$, $a=a_s$, $b=b_s$, $c=c_s'$,
$U=U_s$, $B_*=B_s$, $N=N_s$ in this section. Put $D=L/k$.
Let $H(t,r)=t\log(t/r)-t+r$ for $t,r>0$.

On a parent with $a=bc/d$, the two fine variables are independent
for the density $a/d$. Its mixed entropy increment vanishes,
although $a-b-c+d=(b-d)(c-d)/d$ can be nonzero. Shifting all four
means by one changes the product relation. The two defects
together recover the additive difference required by cancellation.

\begin{lemma}[Mixed entropy bounds]\label{energy}
Uniformly in $k,s$ one has
\begin{align}
 \sum_{i,j}\int_*\frac{|a-b-c+d|^2}{U}
     &\lesssim D^2{\mathcal M},\label{e1}\\
 \sum_{i,j}\int_{*,\,U>10^6,\,N^c} U(1+\log U)
     &\lesssim D^2{\mathcal M}.\label{e3}
\end{align}
\end{lemma}
\begin{proof}
Split each progression into $D$ residue classes of step $L$.
Until the final summation fix one pair of classes. For $u=0,1$
write $a_u^\circ=a+u$ and similarly for $b,c,d$. We call the
integral of $H$ between successive averages an entropy increment.
On each parent $R$, independence of the two coordinates under
normalized Lebesgue measure and the averaging identities give
\[
 \av_R\frac{b_u^\circ c_u^\circ}{d_u^\circ}=d_u^\circ,\qquad
 \int_R a_u^\circ\log v=\int_R v\log v
 \quad(v=b_u^\circ,c_u^\circ,d_u^\circ).
\]
Hence, with $\psi(t)=t\log t$,
\[
 \int_R H(a_u^\circ,b_u^\circ c_u^\circ/d_u^\circ)
 =\int_R[\psi(a_u^\circ)-\psi(b_u^\circ)-\psi(c_u^\circ)+\psi(d_u^\circ)].
\]
All four means have the same integral on $R$, so subtracting the
affine tangent at $1+u$ replaces $\psi$ by $H(\cdot,1+u)$ without
changing this integrated difference. On the whole space Jensen's inequality gives
\[
 0\le\mathcal H_{i,j}:=\int H(E_i^xE_j^y F+u,1+u)
 \le\int H(F+u,1+u)\lesssim\mathcal M .
\]
For endpoints in the fixed classes, telescoping yields
\[
 \sum_{\substack{i_0\le i<i_1\\j_0\le j<j_1}}
   \int H(a_u^\circ,b_u^\circ c_u^\circ/d_u^\circ)
 =\mathcal H_{i_1,j_1}-\mathcal H_{i_1,j_0}
  -\mathcal H_{i_0,j_1}+\mathcal H_{i_0,j_0}.
\]
The summands are nonnegative, so exhaustion gives
\begin{equation}\label{e4}
 \sum_{i,j}\int H(a_u^\circ,b_u^\circ c_u^\circ/d_u^\circ)
 \lesssim{\mathcal M}.
\end{equation}

For $1\le d\le2$ one has
\[
 |a-b-c+d|^2/U\lesssim H(a,bc/d)+H(a+1,(b+1)(c+1)/(d+1)).
\]
Indeed if $bc>30U$, the first term dominates $U$. Otherwise
use $H(t,r)\gtrsim(t-r)^2/(t+r)$ and the identity
\[
 a-b-c+d=(d+1)\left(a+1-\frac{(b+1)(c+1)}{d+1}\right)
           -d\left(a-\frac{bc}{d}\right).
\]
This proves \eqref{e1} for the pair of classes.

An additional estimate is available when a marginal has crossed
the upper threshold. We claim
\begin{equation}\label{e5}
 \sum_{i,j}\int_{*,\,c>8} H(a,c)
 +\sum_{i,j}\int_{*,\,b>8} H(a,b)
 \lesssim {\mathcal M}.
\end{equation}
Fix $i$ and an $x$-parent $I$. The selected $y$-children at
levels $j+L$ are disjoint as $j$ varies, since $c>8$ excludes
every later admissible parent inside such a child. Put
$P=E_{i+L}^xF$ and $Q=E_i^xF$. Joint convexity gives
$H(a,c)\le E_{j+L}^y H(P,Q)$. Integrating over the disjoint
children and summing over $I$, we obtain
\[
 \sum_j\int_{*,\,c>8}H(a,c)
 \le\int H(P,Q)
 =\int H(P,1)-\int H(Q,1).
\]
The equality follows from $E_i^xP=Q$ by integrating
$H(P,Q)=H(P,1)-H(Q,1)-(P-Q)\log Q$ on each coarse atom.
Telescope in $i$ and interchange the variables for the second term.

Finally on $N^c$ we have $B_*\le64$. If $U>10^6$ then
$a$ dominates $U$ up to constants. Since $bc/d\le4096$,
we have $H(a,bc/d)\gtrsim U(1+\log U)$, giving \eqref{e3}
by \eqref{e4}. Sum over the $D^2$ pairs of classes.
\end{proof}

\section{The coarsest approximation}\label{sec:base}
We now specify $\mathcal E$. First remove all points in any
product rectangle of the grids with average of $f$ greater than one.
This costs $O({\mathcal M})$ by the two successive maximal operators.
For clarity, each one-parameter positive maximal operator $M$ used
here is bounded on $L^\infty$ and of weak type $(1,1)$, so
\[
 |\{Mv>t\}|\lesssim t^{-1}\int_{|v|>ct}|v|,
 \qquad \int_{\{Mv>1\}}Mv\lesssim\int\Phi(|v|).
\]
The second follows by integrating the first. In a composition split
the intermediate function at a small fixed constant before applying
the last weak estimate. This proves the asserted bound, also on slices.

The product maximal bound controls the parent mean. A marginal
such as $\tilde b$ still involves a fine average along the first
direction. We truncate the corresponding maximal function at
height one to obtain an integrable function, sum in angle and
in $k$, and only then take the outer dyadic maximal function.
This order gives a single exceptional set for all the layers.
We describe the construction for one of the two marginals.

Fix $k,\theta$. For $i=k\lfloor l/k\rfloor-5$ put
\[
 L_l^{\theta}g(x,y)=2^l\int_0^{2^{1-l}}g(x-z\theta,y)\,dz,\qquad
 G_{k,\theta}=\sup_l L_l^{\theta}(E_{i+L_0}^x f)
                +\sup_l L_l^{\theta}f .
\]
The line maximal operator controls the second supremum.
For the first, fix $y$, let $\delta_l=2^{-i-L_0}\le2^{-l}$,
and write $Q_l(w)$ for the dyadic cube of side $\delta_l$
containing $w$. The kernel in $x$ satisfies
\[
 2^l\delta_l^{-n}
 \big|\{0\le z\le2^{1-l}:w\in Q_l(x-z\theta)\}\big|
 \lesssim \frac{\ii_{B_l(x)}(w)}{|B_l(x)|},
\]
where $B_l(x)$ is centered at $x$ with length $C_n2^{-l}$ along
$\theta$ and transverse sides $C_n\delta_l$. Indeed the indicated
shifts span at most $\sqrt n\,\delta_l$. Both side lengths
are nonincreasing in $l$, so greedy selection in increasing $l$
gives disjoint boxes whose triples cover the centers. The finite covering
argument extends by compact exhaustion, giving uniform weak type
$(1,1)$ on slices, independent of the aspect ratios. The $L^\infty$ bound follows from the masses.
In particular
\[
 G_x=\sum_k\beta_k\int |W_k(\theta,\phi)|
          G_{k,\theta}\ii_{\{G_{k,\theta}>1\}}\,d\sigma,
 \qquad \int G_x\lesssim \mathcal M .
\]
The same construction defines $G_y$. Discard also the sets
$\{M_y^{\rm dyad}G_x>1\}$ and $\{M_x^{\rm dyad}G_y>1\}$ in each
grid choice. Take $\mathcal E$ to be the union of all sets
discarded so far. Its measure is $O(\mathcal M)$.

For a retained output the containing rectangle at generations
$l-5,r-5$ is admissible. Write $\ii_{\dagger}$ for the source
indicator of admissible rectangles at these generations.
Writing $\ii_*$ for the corresponding indicator at $i,j$,
we have $\ii_{\dagger}\le\ii_*$.
At the indicated output one has
$T^k_{l,r}h_0=T^k_{l,r}\tilde h$ by separate cancellation, since
the two subtracted marginals are each constant along the
corresponding coarse cube and the support stays in these cubes.
Furthermore at each fixed $l,r,u,v$ on these outputs,
\begin{equation}\label{eq:matched}
 \sum_k\beta_k P^k_{l,r}(\tilde b+\tilde c+1)\lesssim1 .
\end{equation}
In fact the $y$ average in $\tilde b$ is constant on the whole
$y$ support, so the left side for $\tilde b$ alone is bounded
by $C(1+E_{r-5}^y G_x)$. Crucially, $r-5$ is the same for all
$k$. The proof for $\tilde c$ interchanges the variables.

Changing the parent to match the radius shortens each entropy
increment by fewer than $k$ generations. We check that the
overlap of the shorter increments remains bounded.
With $\tilde U=a_0+\tilde b+\tilde c+\tilde d$ we have
\begin{equation}\label{eq:matchedenergy}
 k^{-2}\sum_{l,r}\int\ii_{\dagger}
                   |\tilde h|^2/\tilde U\lesssim K^2\mathcal M.
\end{equation}
Indeed, fix $l-p,r-q$ first. The two jumps then have lengths
$Kk-(l-p)$ and $Kk-(r-q)$. The entropy argument for \eqref{e1}
works with the two lengths independently. To see this directly,
each mixed increment telescopes into single-generation mixed
increments in the two index intervals. Each single-generation
increment is nonnegative after integration and is counted at most
$K^2$ times as $p,q$ vary, by the step $k$. Now sum over the
$k^2$ fixed choices.

On $\{a_0\le 16\tilde B\}\cup\{U_0\le10^6\}$, with the indicator
$\ii_{\dagger}$, we have $\tilde U\lesssim 1+\tilde b+\tilde c$.
Let $\chi$ be the indicator of this selection, including
$\ii_{\dagger}$. Cauchy--Schwarz in the combined positive measures
and \eqref{eq:matched} give at retained outputs
\[
 \left|\sum_k\frac{\beta_k}{k}T^k_{l,r}(\chi\tilde h)\right|^2
 \lesssim \sum_k\frac{\beta_k}{k^2}
       P^k_{l,r}\left(\chi|\tilde h|^2/\tilde U\right).
\]
Integrate in all output parameters. The positive measures have
bounded mass, so \eqref{eq:matchedenergy} proves a square integral
bound $O(K^2\mathcal M)$. Selections may depend on $k,l,r$.
The same argument applies on any subset of this selection.
To leave the first term of \eqref{remainder}, exclude
$N_0\cap\{a_0>16\tilde B\}$ from $\chi$.

The part outside $N_0$ still to be estimated satisfies
$a_0>16\tilde B$, $U_0>10^6$ and $N_0^c$. On this set
$|\tilde h|\lesssim a_0\le U_0$ on the matched admissible rectangles $\ii_\dagger=1$.
All the support restrictions needed in this bound can therefore
be absorbed in the following common majorant for one block pair.

Set $w_{ij}=U_0\ii_*
\ii_{N_0^c}\ii_{\{U_0>10^6\}}$.
By \eqref{e3},
\begin{equation}\label{wbudget}
 \sum_{i,j}\int\Phi(w_{ij})\lesssim K^2{\mathcal M}.
\end{equation}
A direct $L^1$ sum over a block would cost $k$ after normalization.
Instead we take the square norm of a common test over the block.
The resulting function has moments growing linearly in their
order, precisely the growth that pairs with the logarithm in
\eqref{wbudget}.

Let $E$ be a finite-measure subset of the level set of the large
part at $t$, for the full sum in $k$. Test that sum with a common
norming array of norm $\ii_E$, and denote its entrywise modulus
by $v_{l,r,u,v'}$. For each $k$ let
\[
 Z_{l,r}=\iint_{[1,2]^2}(P^k_{l,r})^* v_{l,r,u,v'}
                                 \,\frac{du\,dv'}{uv'},\qquad
 Z=\left(\sum_{l,r}Z_{l,r}^2\right)^{1/2}.
\]
The adjoints act on space. For $p_0\ge2$,
\begin{equation}\label{moments}
 \|Z\|_{p_0}\lesssim p_0 |E|^{1/p_0}.
\end{equation}
Let $q=(p_0/2)'$ and take $w\ge0$ with $\|w\|_q=1$.
Write $M_\theta^x,M_\phi^y$ for the line maximal operators.
Since the test has pointwise norm $\ii_E$ in $\mathcal S$,
Jensen's inequality and duality give
\[
 \int Z^2w
 \lesssim\int_{\PP}|W_k(\theta,\phi)|
      \left(\int_E M_\theta^x M_\phi^y w\right)d\sigma
 \lesssim p_0^2|E|^{2/p_0}.
\]
Each line maximal operator has $L^q$ norm $O(p_0)$, including
$q=\infty$ when $p_0=2$. Taking square roots proves \eqref{moments}.

Write $Z_{ij}^\circ$ for the square norm on one block pair.
Cauchy--Schwarz over its $k^2$ entries cancels $1/k$, so the
pairing for fixed $k$ is at most $\int\sum_{i,j}w_{ij}Z_{ij}^\circ$.
Split at $Z=R(1+\log^+w_{ij})$. Below this threshold use
$Z_{ij}^\circ\le Z$. Above it use $w_{ij}\le e^{Z/R}$ and
$z\le\epsilon^{-1}+\epsilon z^2$ for $z=Z_{ij}^\circ$.
Since $\sum_{i,j}(Z_{ij}^\circ)^2=Z^2$, \eqref{wbudget} gives
\[
 \int\sum_{i,j} w_{ij} Z_{ij}^\circ
 \lesssim (R+\epsilon^{-1})K^2\mathcal M+\epsilon\int e^{Z/R}Z^2 .
\]
For $R$ sufficiently large, \eqref{moments} yields
\[
 \int e^{Z/R}Z^2
 \le |E|\sum_{a\ge0}\frac{[C(a+2)]^{a+2}}{R^a a!}
 \lesssim |E|.
\]
Summing with $\beta_k$ gives
$t|E|\le C_{R,\epsilon,K}\mathcal M+C\epsilon |E|$.
Choose $C\epsilon<t/2$ and exhaust the level set by sets of
finite measure. Together with the square integral estimate this
controls the coarsest approximation outside \eqref{remainder}.

\section{Spatial cancellation on a product of annuli}
The angular cutoffs give an $L^\infty$ bound growing exponentially
in $k$. To offset it we use cancellation on cubes whose side
length is exponentially smaller than the annular radius. We need
an estimate in terms of the averages of the absolute value on
these cubes, since the input can be very large inside a single cube.
The following variant of the fixed-scale argument in \cite{See}
uses cancellation on small cubes in the full product. Either
frequency can be the larger one.
\begin{lemma}[A joint fixed-scale estimate]\label{lem:jointmicro}
Let $k\ge1$, $s\ge10k$ and $2^{-k}\le R,R'\le1$.
For $\|W\|_\infty\le2^{C_0 k}$ put
\[
 Th(x,y)=\int W(\theta,\phi)
 \int_{R/2}^{R}\int_{R'/2}^{R'}
 h(x-r\theta,y-r'\phi)\,\frac{dr'}{R'}\frac{dr}{R}\,d\sigma(\theta,\phi).
\]
Let $h$ be supported on disjoint dyadic cubes $Q$ of side $2^{-s}$
in $\R^{n+m}$, with $\int_Q h=0$ on every cube and $|h|\le a$
for a nonnegative locally integrable $a$ with
$\sum_Q|Q|(\av_Q a)^2<\infty$.
Then there are $c,C>0$, depending only on $n,m,C_0$, such that
\[
 \|Th\|_2\lesssim 2^{Ck-cs}
 \left(\sum_Q |Q|(\av_Q a)^2\right)^{1/2}.
\]
The same estimate holds if each radius is multiplied by a number
in $[1,2]$, independently. No angular cancellation is needed.
\end{lemma}

At low frequencies a kernel changes little across one source
cube, so the vanishing mean of $h$ gives decay. At high frequencies
the longer frequency vector determines which sphere to partition.
Only directions in a narrow belt around its orthogonal hyperplane
can escape radial oscillation. We estimate that belt by Plancherel
and exploit the oscillation elsewhere. In both estimates a small
enlargement of the spatial kernel lets us work with cube averages.

\begin{proof}
Put $D=n+m$, $b=\sum_Q(\av_Q a)\ii_Q$, and $B=\|b\|_2$.
It suffices first to use finite families and to set $a=0$ off
their union. For a positive kernel majorant $P$, let
$P^\#(z)=\sup_{|w|\le\sqrt D\,2^{-s}}P(z+w)$. Then
\[
 P*a\le P^\#*b,\qquad \|P*a\|_2\le\|P^\#\|_1 B ,
\]
by comparing any two points of a cube. Indeed, on $Q$ the
contribution is bounded by
$(\int_Q a)\inf_{w\in Q}P^\#(z-w)$ at an output point $z$.
In particular the original
convolution density is bounded by $C2^{Ck}$ on a fixed ball.
Constants in exponents of $2^k$ may increase during the proof.

Convolve each radial density on the line with
$\tau^{-1}\gamma(\cdot/\tau)$, where $\gamma\in C_c^\infty((-1,1))$
is nonnegative with integral one and $\tau=2^{-s/4}/32$.
This gives rapid Fourier decay away from the belt while changing
the radial densities only near their endpoints. Denote the resulting operator by $S$.
The error density in physical space is bounded by $C2^{Ck}$
on the part of a fixed ball where at least one radius is within
$\tau$ of an endpoint of its interval. The enlargement just
described has volume $O(\tau+2^{-s})$ there. Consequently
$\|(T-S)h\|_2\lesssim2^{Ck-s/4}B$. The smoothed radial densities
remain supported at distances comparable to $R,R'$ from zero.

Take a smooth low frequency cutoff $\chi(2^{-l}(\xi,\eta))$
with $\chi=1$ on the unit ball, supported in the ball of radius
two, and $l=\lfloor s/2\rfloor$. Write $\psi_l$ for its inverse
Fourier transform and $K$ for the convolution kernel of $S$.
The bound on $K$ and its fixed compact support imply
\[
 |\nabla(\psi_l*K)(z)|\lesssim
 2^{Ck+l}(1+|z|)^{-D-1}
\]
by integrating the Schwartz bound for $\nabla\psi_l$.
Subtracting the translate from the center of each $Q$ and using
$\int_Qh=0$ now gives $\|\psi_l*Sh\|_2\lesssim2^{Ck+l-s}B$.

Divide the remaining multiplier by a smooth homogeneous partition
of unity away from zero into two regions
$|\xi|\gtrsim|(\xi,\eta)|$ and $|\eta|\gtrsim|(\xi,\eta)|$.
Call the first cutoff, including the high frequency factor, $M$.
We estimate this part and then interchange the variables.
Put $\delta=2^{-s/16}$ and partition the first sphere into
measurable cells of radius at most $\delta$ about a maximal
$\delta$-separated set of centers $\nu$. Write $S_\nu$ for the
restriction to the corresponding cell. Its kernel is bounded by
$C2^{Ck}$ and supported in a fixed ball with the first coordinate
in a tube of bounded length and transverse radius $C\delta$ about
the line through $\nu$. Enlarging by $\sqrt D\,2^{-s}$ preserves
the bound $C\delta^{n-1}$ on the volume. Thus
\[
 \|S_\nu h\|_2\lesssim 2^{Ck}\delta^{n-1} B .
\]
Use a smooth multiplier $P_\nu(\xi)$ equal to one on
$|\xi'\cdot\nu|\le2\delta$ and zero for
$|\xi'\cdot\nu|\ge4\delta$, obtained by rescaling a fixed cutoff.
At each $\xi\ne0$ the number of overlapping belts is at most
$C\delta^{2-n}$, since the disjoint caps of radius $\delta/3$
about the relevant centers lie in a belt of measure $O(\delta)$.
The total number of centers is $O(\delta^{1-n})$. By Plancherel and Cauchy--Schwarz,
\[
 \left\|\sum_\nu M P_\nu\,\widehat{S_\nu h}\right\|_2
 \lesssim \delta^{(2-n)/2}
       \left(\sum_\nu\|S_\nu h\|_2^2\right)^{1/2}
 \lesssim 2^{Ck}\delta^{1/2}B .
\]

Off the belts use a smooth dyadic partition $\chi_q$ on
$|(\xi,\eta)|\asymp2^q$, $q\ge l-1$. For directions in the cell
of $\nu$ the localized multiplier is
\[
 m_{\nu,q}=M(1-P_\nu)\chi_q\,
  \widehat\gamma_R(\xi\cdot\theta)\widehat\gamma_{R'}(\eta\cdot\phi),
\]
where $\gamma_R=(R^{-1}\ii_{[R/2,R]})*[\tau^{-1}\gamma(\cdot/\tau)]$
and similarly for $\gamma_{R'}$.
On the support of $m_{\nu,q}$,
\[
 |\xi\cdot\theta|\ge|\xi|\big(|\xi'\cdot\nu|-|\theta-\nu|\big)
 \gtrsim\delta 2^q .
\]
The original radial densities have bounded moments of every
fixed order, and each belt derivative costs $O((\delta2^q)^{-1})=O(1)$.
Rapid decay of $\widehat\gamma$ and its derivatives thus gives,
for every $N$,
\[
 \max_{|\alpha|\le D+2}\|\partial^\alpha m_{\nu,q}\|_\infty
 \lesssim_N(\tau\delta 2^q)^{-N}.
\]
Integration by parts on the band gives
\[
 |\check m_{\nu,q}(z)|\lesssim_N
  2^{Dq}(\tau\delta 2^q)^{-N}(1+|z|)^{-D-1}.
\]
Integrate over the disjoint cells against $|W|$ and apply the
initial comparison with $b$. Since $\tau\delta=2^{-5s/16}/32$,
the total $L^2$ cost is bounded, for $N>8D/3$, by
\[
 C_N2^{Ck}B\sum_{q\ge s/2-2}2^{Dq}(\tau\delta 2^q)^{-N}
 \lesssim_N 2^{Ck-(3N-8D)s/16}B .
\]
Partitioning the second sphere treats the other frequency region.
For countably many cubes with $B<\infty$, the tail estimate gives
$L^2$ convergence of the outputs. Local integrability and compact
kernel support identify the limit with the convolution.
\end{proof}

Later the $x$ resolution will be fixed while the $y$ resolution
tends to infinity. On each $x$ slice the mean still vanishes in
$y$. We can keep a coarse $x$ average on the right by performing
the frequency decomposition entirely in the second variable.

\begin{lemma}[Cancellation in one coordinate]\label{ymicro}
Keep the kernel and radii in Lemma~\ref{lem:jointmicro}.
Let $t\ge10k$ and partition space into products $I'\times J'$
of cubes of fixed side at most one in $x$ and side $2^{-t}$
in $y$. Let $P$ be averaging on these products. Suppose
$z$ is locally integrable and $P|z|\in L^2$. If
$\int_{J'}z(x,y)\,dy=0$ for every $J'$ and almost every $x$, then
\[
 \|Tz\|_2\lesssim 2^{Ck-ct}\|P|z|\|_2 .
\]
\end{lemma}
\begin{proof}
Here the coarse $x$ scale need not decrease with $t$. We detail
the changes in Lemma~\ref{lem:jointmicro}. For a kernel majorant
use the supremum over displacements of size at most $\sqrt n$
in $x$ and $\sqrt m\,2^{-t}$ in $y$. Young's inequality then
bounds the convolution against $|z|$ by the integral of this
enlarged majorant times $\|P|z|\|_2$ in $L^2$.
Smooth only the second radial density at scale $2^{-t/4}/32$.
The error is supported in two thin $y$ shells times a fixed
$x$ ball and costs $O(2^{Ck-t/4})$ times this norm.

Use the low frequency cutoff at $2^{\lfloor t/2\rfloor}$ in the
second frequency alone. Its smoothed kernel has $y$ gradient
bounded by
\[
 C2^{Ck+t/2}\ii_{\{|x|\le 3\}}(1+|y|)^{-m-1}.
\]
Subtract its value at the center of the $y$ source cube while
holding the $x$ source fixed. This gives the factor
$2^{Ck-t/2}$. At high frequencies partition the second sphere
at $\delta=2^{-t/16}$. The enlarged $y$ tube volume remains
$O(\delta^{m-1})$, and the enlarged $x$ volume is bounded.
The same belt count and Plancherel in $y$ give $2^{Ck}\delta^{1/2}$.
For the complementary frequency region hold the $x$ displacement
fixed. The $x$ annular density times $W$ is bounded by
$C2^{Ck}\ii_{\{|x|\le 3\}}$ uniformly in the second direction.
The integration by parts in the preceding proof now takes place
only in $\eta$, the $y$ frequency. For $q\ge t/2-2$ the resulting
bound, summed over the angular cells at this band, is
\[
 C_N 2^{Ck+mq}(2^{-5t/16}2^q/32)^{-N}
 \ii_{\{|x|\le 3\}}(1+|y|)^{-m-1}.
\]
The enlarged integral is summable with the asserted decay.
This proves the lemma, also with the two coordinates interchanged.
\end{proof}

\section{Recovery from the fine averages}\label{sec:tail}
An increment between two fine averages has mean zero at the
earlier scale. The gain from Lemma~\ref{lem:jointmicro} is
exponential in its depth, so we can allow the density to grow
at a smaller exponential rate. We stop as soon as it exceeds
this allowance. The unresolved difference then still has mean
zero on the preceding cells, whose density remains controlled.

Let $c,C$ be the constants valid in Lemmas~\ref{lem:jointmicro} and~\ref{ymicro}, with
$C_0=4$. Fix $0<\eta<c/10$, and choose $K$ so large that
$2^{\eta K}>10^6$, $Kk\ge10(k+5)$ and
\[
  2^{C(k+5)-cL_s+\eta L_s/2}\le2^{-cL_s/2}
  \qquad(k\ge1,\ s\ge0).
\]
We also take $K$ large enough for all numerical inequalities
in Section~\ref{sec:zero}, in particular
$H_k>10^6+64(1+\max(n,m)Kk)$.
On admissible parents $\tau>0$ gives
$U_0\le H_k^2+2H_k+2\le 2^{\eta L_0}$.
Within one block write $E^{(s)}=E_{i+L_s}^xE_{j+L_s}^y$.
Then $E^{(s)}h=h_s$, $E^{(s)}|h|\le U_s$ and
$E^{(s)}U_{s+1}=U_s$. In particular $\tau$ is a stopping time
for this filtration. Telescoping at the source gives, almost everywhere,
\begin{equation}\label{eq:split}
 h=h_0+\sum_{s\ge0}\ii_{\{\tau>s\}}(h_{s+1}-h_s)
       +\sum_{s\ge0}\ii_{\{\tau=s\}}(h-h_s).
\end{equation}
For a finite value of $\tau$ the identity is algebraic. Dyadic
differentiation after a fixed change of aspect ratio gives it on
$\{\tau=\infty\}$. For bounded compactly supported inputs the
identities also pass to each fixed convolution by dominated
convergence.

For a function $z$ of integral zero on every level $s$ cell, we
have, at each annulus pair in this block,
\begin{equation}\label{eq:gain}
 \|T^k_{l,r}z\|_2\lesssim
 2^{C(k+5)-cL_s}\|E^{(s)}|z|\|_2.
\end{equation}
Indeed the change of coordinates $(x,y)\mapsto(2^ix,2^jy)$
makes the cells cubes of side $2^{-L_s}$. Each new outer radius
before multiplication by $u,v$ belongs to $[2^{-(k+5)},1]$.
Apply Lemma~\ref{lem:jointmicro} with parameters $k+5,L_s$ and
majorant $|z|$. The proof uses only the geometry of the cubes,
so translations of their grid are allowed. The two $L^2$ norms
scale by the same factor. The bound is uniform in $u,v$.
Throughout, squaring and summing over $k^2$ annulus pairs cancels
the squared normalization $k^{-2}$.

\subsection*{Increments before stopping}
Set $z_s=\ii_*\ii_{\{\tau>s\}}(h_{s+1}-h_s)$. This has zero
integral on the level $s$ cells because the selection is constant
there. Conditional Cauchy--Schwarz gives
\[
 (E^{(s)}|z_s|)^2\le
 2\ii_*\ii_{\{\tau>s\}}U_s
 \left(\frac{|h_s|^2}{U_s}
     +E^{(s)}\frac{|h_{s+1}|^2}{U_{s+1}}\right).
\]
Since $U_s\le2^{\eta L_s}$ on the selected cells, \eqref{e1} at
two successive levels implies
\[
 \sum_{i,j}\|E^{(s)}|z_s|\|_2^2
 \lesssim 2^{\eta L_s}(2^{s+1}K)^2\mathcal M .
\]
By \eqref{eq:gain} the $L^2(\mathcal S)$ cost for fixed $k,s$,
including $1/k$, is at most
$C 2^{-cL_s/2}2^{s+1}K\mathcal M^{1/2}$. The sum over $s$ is
uniform in $k$. Sum with the coefficients $\beta_k$.

\subsection*{The stopped differences}
At a stopping cell $U_s$ may exceed its threshold by an
arbitrarily large factor as the depth varies. We use the entropy
estimate for its mass and the preceding average for its size.
For $s\ge1$ put $z=\ii_*\ii_{\{\tau=s\}\cap N_s^c}(h-h_s)$. It has zero
integral on every level $s$ cell and hence on every level $s-1$
cell. Since $E^{(s)}|h-h_s|\le2U_s$,
\[
 E^{(s-1)}|z|\le
 2\ii_*E^{(s-1)}(U_s\ii_{\{\tau=s\}\cap N_s^c})
 \le 2\ii_*\ii_{\{\tau\ge s\}}U_{s-1}
 \le2\cdot2^{\eta L_{s-1}}.
\]
Multiplying the first upper bound by the last one and integrating,
we obtain by \eqref{e3}
\[
 \sum_{i,j}\|E^{(s-1)}|z|\|_2^2
 \lesssim 2^{\eta L_{s-1}}(2^sK)^2\mathcal M .
\]
Use \eqref{eq:gain} at $s-1$ and sum as above.

At $s=0$ we will use the positive majorant obtained by enlarging
the radial intervals to $[2^{-l-1},2^{1-l}]$ and
$[2^{-r-1},2^{1-r}]$, with densities $2^l,2^r$, and replacing
$W_k$ by $|W_k|$. It dominates all choices of $u,v$ and has
bounded mass. Thus the normalized $L^1(\mathcal S)$ cost of
inputs $z_{l,r}$ at fixed $k$ is at most
$Ck^{-1}\sum_{l,r}\|z_{l,r}\|_1$. The initial stop will be
treated in Section~\ref{sec:zero}.

\section{Removing all later stops with a dominant marginal}\label{sec:later}
We now estimate the terms with $s\ge1$, $\tau=s$ and $N_s$ in
\eqref{eq:split}. By symmetry take $b_s$ to be the larger marginal.
We actually allow any selection $D_{ij}$ measurable on level $s$
cells and contained in
\[
 \{\text{admissible parent},\ b_s>64,\ U_{s-1}\le 2^{\eta L_{s-1}}\}.
\]
Fix $k,s$, put $L=L_s$, $D_*=L/k$, $b=b_s$, and use $D$ to
denote the indicator of $D_{ij}$. In this section $E_j$ without
a superscript averages in $y$. Write, for integers $t\ge0$,
\[
 P_t=E_{j+t}F,\qquad A_t=E^x_{i+L}P_t,\qquad
 C_t=E^x_i P_t,\qquad R_t=b C_t/d .
\]
Thus $A_0=b$, $C_0=d$, and $R_0=b$. These local symbols are
independent of the earlier angular and dimensional constants.

\subsection*{A vertical energy estimate}
A large $b$ prevents a second admissible $x$ parent further along
the same path in a fixed residue class. This allows us to sum
vertical increments of $P$. Passing to $C$ averages in $x$
across the selected set, so the same argument cannot be applied
directly. The density $R_t$ restores the factor $b/d$ and can
be compared to $A_t$ by the mixed entropy.

For $0\le t\le t'$ let $\Delta Q=Q_{t'}-Q_t$. We claim
\begin{equation}\label{vert}
 \sum_{i,j}\int D
 \left(\frac{|\Delta P|^2}{P_t+P_{t'}}
      +\frac{|\Delta C|^2}{C_t+C_{t'}}\right)
 \lesssim D_* (1+t'/k)\mathcal M .
\end{equation}
Fix $j$ and split the $i$ progression into $D_*$ classes of step
$L$. The mean $b>64$ at $i+L,j$ excludes every later admissible
parent on the same path in that class. Hence $\sum_i D\le D_*$.
The first fraction is $\lesssim H(P_{t'},P_t)$, and telescoping in
$y$ counts each generation at most $1+(t'-t)/k$ times. Thus
\[
 \sum_{i,j}\int D H(P_{t'},P_t)
 \le D_*\sum_j\int H(P_{t'},P_t)
 \lesssim D_*(1+(t'-t)/k)\mathcal M .
\]
For the second fraction use $b/d\ge1$ on $D$ and insert
$\sqrt{A_t},\sqrt{A_{t'}}$ between the square roots of $R$.
Since $(\sqrt v-\sqrt w)^2\le H(v,w)$,
\begin{align*}
 \frac{|\Delta C|^2}{C_t+C_{t'}}
 &\le 2|\sqrt{C_{t'}}-\sqrt{C_t}|^2
 \le 2|\sqrt{R_{t'}}-\sqrt{R_t}|^2\\
 &\le 6\big[H(A_t,R_t)+H(A_{t'},R_{t'})+H(A_{t'},A_t)\big].
\end{align*}
The first two entropies have jumps $(L,t)$ and $(L,t')$ in
\eqref{e4}. Even without $D$, their sum costs
$O(D_*(1+t'/k)\mathcal M)$ by the counting in \eqref{eq:matchedenergy}.
For the last, joint convexity and $E^x_{i+L}D=D$ give
\[
 \int D H(A_{t'},A_t)
 \le\int D E^x_{i+L}H(P_{t'},P_t)=\int D H(P_{t'},P_t).
\]
This proves \eqref{vert}. Taking the lower level to be zero gives
\begin{equation}\label{vert2}
 \sum_{i,j}\int D\,[H(A_t,b)+H(A_t,R_t)]
 \lesssim D_* (1+t/k)\mathcal M .
\end{equation}

\subsection*{Two initial differences}
We first separate the error in the fine $x$ average from the
tail in $y$. For the former the existing joint cancellation
estimate suffices. For the latter we move to a depth $AL$ at
which the vertical stopping threshold exceeds even the largest
possible value of the fixed marginal $b$.

We have the identity
\begin{equation}\label{two}
 D(h-h_s)=D(I-E^x_{i+L})(P_L-P_0)
              +D(I-E_{j+L})(I-E_i^x)F .
\end{equation}
Choose an integer $A>1$ large enough depending only on $n,m,\eta$
that $2^{\eta AL}/4\ge 2^{1+\max(n,m)L}e^{2k+2}$ for
$L\ge Kk$ and that for $t\ge AL$,
\[
 b\le 2^{1+nL}\le 2^{\eta t}/100
\]
on every admissible parent. This follows by nesting the $x$ cubes.
Write $t_0=AL$. In the second term of \eqref{two} first take the
difference $D[(P_{t_0}-P_L)-(C_{t_0}-C_L)]$.

Both this difference and the first term in \eqref{two} integrate
to zero on every level $s$ cell. For either input $z$ we have
\begin{equation}\label{oldcell}
 \sum_{i,j}\|E^{(s-1)}|z|\|_2^2
 \lesssim 2^{\eta L_{s-1}}D_*(1+t_0/k)\mathcal M.
\end{equation}
To verify this, for $\Delta P$ use
\[
 (E^{(s-1)} D|\Delta P|)^2
 \le E^{(s-1)}(P_t+P_{t'})
       \ E^{(s-1)}\left(D\frac{|\Delta P|^2}{P_t+P_{t'}}\right).
\]
For $t,t'\ge L$ the first factor is $2a_{s-1}$. For $t=0,t'=L$
it is $b_{s-1}+a_{s-1}$. Both are at most $2U_{s-1}$, which
is bounded by $2\cdot2^{\eta L_{s-1}}$ wherever the second
factor is nonzero. The bound also works for $\Delta C$ by
nesting. The extra $E^x_{i+L}$ in the first term of \eqref{two}
can be removed in the positive average since $D$ is constant
on its $x$ cubes and $E^{(s-1)}$ is coarser. Apply \eqref{vert}.
By \eqref{eq:gain} at $s-1$ the normalized $L^2(\mathcal S)$
norm for these terms is thus at most
$C2^{-cL_{s-1}/2}D_*\mathcal M^{1/2}$.

\subsection*{The finer vertical differences}
Beyond $AL$ further refinement in $x$ would lose the
disjointness just obtained. We freeze the $x$ grid, refine only
in $y$, and use the sum $A_t+C_t$ to control the absolute value
of the vertical difference on the resulting rectangles.

Let $t_h=2^h AL$ for $h\ge0$ and
\[
 \rho=\min\{h\ge0:A_{t_h}+C_{t_h}>2^{\eta t_h}\}.
\]
The index $\rho$ is a stopping time for the filtration with
averaging $Q_t=E^x_{i+L}E_{j+t}$ at these values of $t$.
We need the estimate
\begin{equation}\label{ystop}
 \sum_{i,j}\int D\ii_{\{\rho=h\}}(A_{t_h}+C_{t_h})
 \lesssim D_* (1+t_h/k)\mathcal M.
\end{equation}
Indeed on this selection $A_t+C_t>100b$, with $t=t_h$.
If $A_t\ge (A_t+C_t)/4$, then $H(A_t,b)$ dominates
$A_t+C_t$. Otherwise $R_t\ge C_t>3A_t$ so $H(A_t,R_t)$
does so. Use \eqref{vert2}.

Write $V=(I-E_i^x)F$, $V_t=P_t-C_t$. It remains to treat
\[
 D(V-V_{t_0})=
 \sum_{h\ge0}D\ii_{\{\rho>h\}}(V_{t_{h+1}}-V_{t_h})
 +\sum_{h\ge0}D\ii_{\{\rho=h\}}(V-V_{t_h}).
\]
Here the empty stopping set gives $\rho=\infty$. The identity follows
by telescoping and dyadic differentiation in $y$. All terms
have cancellation in $y$ at their starting scale
for almost every fixed $x$. At $h=0$ in the stopped sum, denoting
the input by $z$, we have
\[
 Q_{t_0}|z|\le 2D\ii_{\{\rho=0\}}(A_{t_0}+C_{t_0}).
\]
The $E^{(s-1)}$ average of the right side is bounded by
$4\cdot2^{\eta L_{s-1}}$ on account of $D$, since the averages
of $A_{t_0},C_{t_0}$ are $a_{s-1},c_{s-1}'$. Thus
\eqref{ystop} gives \eqref{oldcell}. This input has zero mean
on each level $s-1$ cell and is covered by \eqref{eq:gain}.

For every $h\ge0$, group the increment at $h$ and the stop at
$h+1$, with $t=t_h,t'=2t$. For either input $z$ one has
\[
 \sum_{i,j}\|Q_t |z|\|_2^2
 \lesssim 2^{\eta t}D_*(1+t'/k)\mathcal M .
\]
For the increment use the conditional Cauchy--Schwarz proof of
\eqref{oldcell}, now with $Q_t$ and the bound for $A_t+C_t$
on $\{\rho>h\}$, followed by \eqref{vert}. For the stop use
\[
 Q_t |z|\le2 Q_t(D\ii_{\{\rho=h+1\}}(A_{t'}+C_{t'}))
       \le 2\ii_{\{\rho>h\}}(A_t+C_t)
\]
and \eqref{ystop}. The two inputs have mean zero on each
$y$ cube at generation $j+t$ for almost every $x$.
After the same dilation as in \eqref{eq:gain}, apply
Lemma~\ref{ymicro} with $x$ side $2^{-L}$ and $y$ side $2^{-t}$.
The cost in $L^2(\mathcal S)$ including normalization is at most
\[
 C2^{-ct/2}\big[D_*(1+2t/k)\big]^{1/2}\mathcal M^{1/2}.
\]
Sum in $h$ and then $s\ge1$. All bounds are uniform in $k$,
so summation with $\beta_k$ is allowed. Interchanging $x,y$
covers the other dominant marginal. This removes every later
stop from the remainder.

\section{The initial stop and the remaining ratios}\label{sec:zero}
Section~\ref{sec:base} left the first term of \eqref{remainder}.
For $\ii_{\{\tau=0\}}(h-h_0)$ we have no preceding scale.
An absolute estimate over $k^2$ annulus pairs costs a factor $k$.
When both marginals are large, or when the joint average alone is
very large, an entropy increment supplies this factor. Treating
those cases first leaves two separate marginal stops, to which
we can apply the vertical argument of Section~\ref{sec:later}.

\subsection*{Separating the two marginal stops}
For $L=L_0$ and $H_k=2^{\eta L/4}$, the initial stop is
the union of $b_0>H_k$, $c_0'>H_k$ and $a_0>H_k^2$.
Adding the two marginal indicators counts their intersection
twice and misses the stop due to $a_0$ alone. We estimate these
two errors together.
Write $a=a_0$, $b=b_0$, $c=c'_0$, $B_0=\max(b,c)$ and
$H_*=H_k$ in the next estimate. Let
\[
 \mathcal X=\{b>H_*,\, c>H_*\}
          \cup\{a>H_*^2,\,B_0\le H_*\}.
\]
On admissible rectangles we have
\begin{equation}\label{crossbudget}
 k\sum_{i,j}\int_{*,\,\mathcal X} U_0\lesssim K^2\mathcal M.
\end{equation}
Since $\log H_*\gtrsim k$, on $\{b,c>H_*\}$ we have
\[
 \begin{aligned}
 a\ge\sqrt{H_*}B_0&\implies H(a,B_0)\gtrsim kU_0,\\
 a<\sqrt{H_*}B_0&\implies bc/d\ge H_*B_0/2
       \gtrsim\sqrt{H_*}U_0\implies H(a,bc/d)\gtrsim kU_0 .
 \end{aligned}
\]
On $\{a>H_*^2,\,B_0\le H_*\}$ we have $a>H_*B_0$. Use
$H(a,B_0)$ if $B_0>8$ and $H(a,bc/d)$ otherwise, since then
$bc/d\le64$. Hence on admissible parents
\[
 kU_0\ii_{\mathcal X}
 \lesssim H(a,bc/d)+\ii_{\{B_0>8\}}H(a,B_0).
\]
Summing \eqref{e4} and \eqref{e5} over $K^2$ pairs of classes
proves \eqref{crossbudget}. Both errors are selected on level
zero cells, where $E^{(0)}|h-h_0|\le2U_0$. The radial majorants
of Section~\ref{sec:tail} therefore bound their $L^1(\mathcal S)$
cost by $C\sum_k\beta_k k\sum_{i,j}\int_{*,\,\mathcal X}U_0
\lesssim\mathcal M$.

It remains by symmetry to study $D(h-h_0)$ with
$D=\ii_*\ii_{\{b_0>H_k\}}$. Use the notation of
Section~\ref{sec:later} with $s=0$, $L=Kk$ and $b=b_0$.
The proofs of \eqref{vert} and \eqref{vert2} use only
admissibility and $b>64$. They are valid here.
They are also valid with the extra fraction
$|\Delta A|^2/(A_t+A_{t'})$ in \eqref{vert}, by the same Jensen
argument. In particular for all $t\le AL$,
\begin{equation}\label{smallc}
 \sum_{i,j}\int D C_t\ii_{\{C_t>16\}}\lesssim H_k^{-1}\mathcal M.
\end{equation}
In fact if $C_t>16$ and $A_t<R_t/2$, then $H(A_t,R_t)$
dominates $b C_t$. Otherwise $A_t\ge R_t/2\ge4b$ and $H(A_t,b)$
does so. Apply \eqref{vert2}.

\subsection*{Very fine vertical scales}
Put $t_0=AL$ and use the vertical stop $\rho$ of
Section~\ref{sec:later}. In the expansion of $D(V-V_{t_0})$
each increment at $h\ge0$ and each stop at $h+1$ is estimated
on the vertical grid at $t_h$, without using the
joint level $s-1$. Only $\rho=0$ requires a new argument.
The gap between $2^{\eta AL}$ and the upper bound for $b$
was chosen to give the following extra factor $k$.
\[
 k\sum_{i,j}\int D\ii_{\{\rho=0\}}(A_{t_0}+C_{t_0})
 \lesssim\mathcal M.
\]
For this use the choice of $A$ giving
$2^{\eta AL}/4\ge 2^{1+nL}e^{2k+2}$.
When $A_{t_0}$ is at least one quarter of the sum,
$H(A_{t_0},b)$ dominates $k(A_{t_0}+C_{t_0})$.
Otherwise $C_{t_0}>16$ and \eqref{smallc} suffices, since
$k/H_k$ is bounded. The absolute radial majorant now controls
the initial vertical stop.

\subsection*{The finite vertical differences}
It remains to connect the vertical grid at depth $AL$ back
to the annular scale. Subtracting the average at the actual
radius preserves cancellation and produces the denominator $Y$
needed in the matched estimate \eqref{eq:matched}. This separates
the differences with bounded ratio from the two terms that
will enter the positive estimate.

Write $u_0=r-5-j\in[0,k)$. Subtracting the vertical tail gives
\[
 D(h-h_0)-D(V-V_{AL})
 =D\big[V_{AL}-A_L+C_L-(P_0-A_0)\big].
\]
At retained outputs $\ii_*=1$ throughout the source support
by admissibility of the parent. For fixed $x$, both $D(P_0-A_0)$
and $D(P_{u_0}-A_{u_0})$ are constant on the matched $y$ cube
containing the support. Separate cancellation lets us exchange
them under $T^k_{l,r}$, giving the input
\begin{equation}\label{finite}
 D\left[(P_{AL}-P_{u_0})-(A_L-A_{u_0})
             -(C_{AL}-C_{u_0})+(C_L-C_{u_0})\right].
\end{equation}
For $t=L,AL$ put $M_t=\max(C_t,C_{u_0})$. Then
\begin{align*}
 |C_t-C_{u_0}|\ii_{\{M_t>16\}}
 &\le C_t\ii_{\{C_t>16\}}+C_{u_0}\ii_{\{C_{u_0}>16\}},\\
 |C_t-C_{u_0}|^2\ii_{\{M_t\le16\}}
 &\le 32\,\frac{|C_t-C_{u_0}|^2}{C_t+C_{u_0}}.
\end{align*}
The first bound costs $O(\mathcal M)$ in $L^1(\mathcal S)$ by
\eqref{smallc} and $k/H_k\lesssim1$. The second costs
$O(\mathcal M)$ in squared $L^2(\mathcal S)$ by \eqref{vert}
at fixed offsets, Young's inequality and summation with $k^{-2}$.

For $(X,Y)=(P_{AL},P_{u_0})$ or $(A_L,A_{u_0})$, disjointness
and Jensen as in \eqref{vert} give, for fixed offsets,
\begin{equation}\label{verticalratio}
 \sum_{i,j}\int D H(X,Y)\lesssim\mathcal M .
\end{equation}
The bound \eqref{eq:matched} applies to $Y=\tilde b$ directly and
to $Y=E_{r-5}^y F$ by the line maximal term in $G_{k,\theta}$
of Section~\ref{sec:base}.
For $\chi=D\ii_{\{X\le16Y\}}$ we have
$\chi|X-Y|^2/Y\lesssim D H(X,Y)$ since $X+Y\le17Y$ on $\chi$.
As after \eqref{eq:matchedenergy}, Cauchy--Schwarz gives
\[
 \left|\sum_k\frac{\beta_k}{k}T^k_{l,r}(\chi(X-Y))\right|^2
 \lesssim\sum_k\frac{\beta_k}{k^2}P^k_{l,r}\big(D H(X,Y)\big).
\]
Integration and \eqref{verticalratio} bound the squared
$L^2(\mathcal S)$ cost by $O(\mathcal M)$. The two pieces of
\eqref{finite} with $X>16Y$ give $B^x_{l,r}$ on admissible parents in \eqref{remainder}.
The other marginal stop gives $B^y_{l,r}$.

\begin{proof}[Proof of Theorem~\ref{main}]
Combine \eqref{eq:split} with Sections~\ref{sec:base}--\ref{sec:zero}
and Chebyshev's inequality. This proves the reduction.
\end{proof}

\section{A common form for the remaining arrays}\label{sec:vcform}
We use $P=1,2,4,\ldots$ to index ranges of the logarithm. The
angular layer index $k$ also runs over powers of two. Fix one
grid pair, and denote the enlarged mask of eligible outputs by
$\sigma_l^x\sigma_r^y$. Each mask is constant on the corresponding
cubes at generation $l$ or $r$. The enlarged segments in what
follows remain in the selected generation $l-5,r-5$ rectangles.

\subsection*{Orientation and disjointness}
The two signs in $B^x_{l,r}$ can now be estimated separately.
We use the large $x$ marginal to limit the number of $x$ parents
through a point. This leaves the $y$ coordinate free for a
comparison of densities along the radii. Orienting the term
with $\tilde h$ by its larger block marginal gives exactly the
same disjointness estimate.

Each term in \eqref{remainder} is divided into a bounded number of
pieces. After interchanging coordinates if necessary, every
piece has the following description. Write $L=Kk$ and fix one of
\[
 (S_l,N)=(E^x_{i+L},L)\quad\text{or}\quad(I,AL).
\]
Set
\[
 s=r-5,\qquad t=j+N,\qquad
 X=S_l E_t^y F,\quad Y=S_l E_s^y F .
\]
The input on the piece has modulus at most $2X$, and $X>16Y$.
It is supported on a set with indicator $D_{lr}$ which is
measurable at the $y$ generation $s$, constant on the averaging
cubes of $S_l$ when present, and satisfies
\begin{equation}\label{disi}
 \sum_{l:\, l-p=u} D_{lr}\le K
 \quad\text{for each fixed }r,\ 0\le u<k.
\end{equation}
In this sum $p=k\lfloor l/k\rfloor$ varies. The actual source
mask can be smaller and can depend on $P$. It is measurable
at the $y$ generation $t$.

Here are the choices. For the two differences of $B^x_{l,r}$,
use respectively $(I,AL)$ and $(E^x_{i+L},L)$, and include
the admissibility restriction at the source. For the first term
of \eqref{remainder}, orient by the larger of $b_0,c_0'$,
assigning ties once. If it is $b_0$, take $(E^x_{i+L},L)$.
On this term $X=a_0>16\tilde B\ge16Y$ and
$\tilde d\le2$ after including the restriction $\ii_\dagger$.
Hence $|\tilde h|\le2X$. The opposite orientation and the
$B^y$ terms follow by transposition.

In all three cases use the same larger indicator
\[
 D=D_{lr}=\ii_*\ii_{\{b_0>64\}} .
\]
For \eqref{disi} split the $p$ progression into $K$ classes
of step $Kk$. At fixed $r$ and offset $u$, a selected $x$
child precludes all later admissible parents along the same
path in its class, since its mean at the fixed $y$ level $j$
is greater than $64$.

Keep all original restrictions and group the selected sources
according to the ratio $X/Y$, including in the first term where
$Y$ need not be the larger matched marginal. Put
\[
 z_{lrP}=X\chi_{lrP},\qquad
 \chi_{lrP}\le D\ii_{\{P\le\log(X/Y)<2P,\ X>16Y\}} .
\]
The indicator is that of the actual selection in this range.
For fixed $k,l,r$ these indicators are disjoint over $P$, and
$z_{lrP}$ is constant in $y$ on the cubes of generation $t$.
Nesting gives $P\le C_2 k$ with a dimensional choice of $C_2$,
since $X/Y\le 2^{m(t-s)}$. In the remainder of the proof the
index $k$ of $X,Y,z_{lrP}$ and of various other functions is
sometimes suppressed.

\subsection*{Common data for a block of radii}
The grid argument in Section~\ref{pack} will compare two different
values of $r$. A majorant chosen separately for each $r$ would
give two unrelated functions in those comparisons. We replace
the varying denominator $Y$ by its smallest value in the block.
The cost of this replacement is controlled by the small amount
of $X$-mass where an average of $X$ falls far below its initial value.

The functions $X,D$ are fixed as $r$ varies within one block
with the same $j$, and $Y=E_s^y X$. Define
\[
 Y_*=\min_{j\le s<j+k}E_s^y X,\qquad
 U_P=D X\ii_{\{X>16,\ X\ge e^P Y_*\}},\qquad
 A_{kP}=\frac{P}{k}\sum_{l,j}\int U_P .
\]
We have $z_{lrP}\le U_P\le2S_l E_t^y f$ and
\begin{equation}\label{newmass}
 k^{-2}\sum_{l,r}\int z_{lrP}\le A_{kP}/P,\qquad
 \sum_P A_{kP}\lesssim \mathcal M .
\end{equation}
The first bound counts at most $k$ values of $r$ per block.
For the second, the geometric sum $\sum_P P U_P$ is bounded
by $2D X\log(X/Y_*)$ on $X\ge eY_*$ and is zero elsewhere.
On a cube $J_0$ of generation $j$ with $x$ fixed, put
$u=E_j^y X$. We claim
\[
 \int_{J_0} X\log(X/Y_*)\ii_{\{X\ge eY_*\}}
      \lesssim \int_{J_0} H(X,u).
\]
Write $v_1=\log^+(X/u)$ and $v_2=\log^+(u/Y_*)$.
On the indicated set, $v_1+v_2\ge1$ and
\[
 \log(X/Y_*)\le 2\sum_{\ell=1}^2 v_\ell\ii_{\{v_\ell\ge1/2\}}.
\]
For $v_1\ge1/2$ we have $Xv_1\lesssim H(X,u)$. To handle $v_2$,
decompose $F_v=J_0\cap\{Y_*\le ue^{-v}\}$, $v\ge1/2$, into
the disjoint maximal cubes $Q$ with $\av_Q X\le ue^{-v}$
among generations $j,\ldots,j+k-1$.
Jensen gives $\av_Q H(X,u)\ge H(\av_Q X,u)\gtrsim u$, so
\[
 M(v):=\int_{F_v}X\le ue^{-v}|F_v|
       \lesssim e^{-v}\int_{J_0}H(X,u).
\]
The claim follows by integrating the tail,
\[
 \int_{J_0}Xv_2\ii_{\{v_2\ge1/2\}}
   =\tfrac12 M(1/2)+\int_{1/2}^\infty M(v)\,dv
   \lesssim\int_{J_0}H(X,u).
\]

Now $D$ is constant in $y$ on $J_0$. Move $S_l$ outside $H$
by convexity, integrate it out against $D$ and apply
\eqref{disi} at fixed offset in $l$. Telescoping in $y$ over
$[j,j+N)$ costs bounded multiplicity since $j$ has step $k$.
There are $k$ choices of offset. This gives the second bound
in \eqref{newmass}.

\subsection*{Matched averages}
Use $L_l^\theta$ from Section~\ref{sec:base} and its analogue
$L_r^\phi$ in $y$. Both have mass two. With $d\nu_k=|W_k|\,d\sigma$,
the matched estimate at selected outputs outside $\mathcal E$ reads
\begin{equation}\label{vcparent}
 \sum_k\beta_k\int L_l^\theta Y\,d\nu_k\lesssim1.
\end{equation}
Here $L_l^\theta$ acts in $x$, and $Y$ is constant on the
matched $y$ parent. The choice $S_l=I$ uses the ordinary line
term in $G_{k,\theta}$.

Let $v_{lr}\ge0$ be supported at retained outputs selecting
the indicated grids, with $\sum_{lr}v_{lr}^2\le\ii_E$ for a set
$E$ of finite measure. These are tests for a positive majorant
independent of $u,v$ in the annuli, so that the radial parameter
norms cost only a constant. A useful consequence of
\eqref{vcparent} is
\begin{equation}\label{xdual}
 \sum_{k,l,r}\beta_k\int\!\!\int
 Y |(L_l^\theta)^*v_{lr}|^2\,dx\,dy\,d\nu_k\lesssim |E|.
\end{equation}
To verify this, Jensen's inequality gives
$|(L_l^\theta)^*v_{lr}|^2\le2(L_l^\theta)^*(v_{lr}^2)$.
After moving the adjoint back, sum first over $k$ by
\eqref{vcparent} at the output points of $v_{lr}$, and then
use $\sum_{l,r}v_{lr}^2\le\ii_E$.
The integral on the left may be restricted to any smaller set.

\subsection*{The pairing to be estimated}
Fix an orientation and a choice of $S_l,N$. The next proposition
is the positive estimate needed for the remainder.

\begin{proposition}\label{positive}
For the functions $z_{lrP}$ defined above there exists an
exceptional set of measure at most $C\mathcal M$, independent
of the tests, such that for every finite-measure set $E$ off
this set and every admissible test array $v_{lr}$ as above,
\begin{equation}\label{target}
 \sum_{k,l,r,P}\frac{\beta_k}{k}
    \iint v_{lr}\left(\int L_l^\theta L_r^\phi z_{lrP}
                         \,d\nu_k\right)dx\,dy
 \lesssim \mathcal M+\sqrt{\mathcal M |E|}.
\end{equation}
\end{proposition}
We take the union of $\mathcal E$ with the additional exceptional
sets of Section~\ref{sec:env}. The positive array in \eqref{target}
dominates, up to a constant, the contribution of the chosen term
at every $u,v$ by enlarged line segments. Its $\ell^2_{l,r}$ norm
can be tested by a nonnegative norming vector on $E$.
The same test is used for all $k,P$ and directions. All further
splittings and signed differences of positive kernels take place
inside this pairing. We can start with finite ranges throughout.

For clarity, the three dyadic indices used below have distinct
roles. The index $k$ measures the logarithmic size of the kernel.
The index $P$ measures the logarithm of the source ratio $X/Y$,
and $h$ will measure the resolution of the angular partition.
They satisfy $1\le h\le P\le C_2k$. All three are powers of two.
The spatial annulus indices $l,r$ range over ordinary integers.

\section{An angular partition and smoothing in the second variable}
We now begin the proof of Proposition~\ref{positive}.
At frequency $\xi$, the multiplier of a line average depends on
the direction only through $2^{-r}\xi\cdot\phi$. For large values
of this scalar the radial integral is small. For bounded values
we need its variation within an angular cell to be small.
The boundaries of the corresponding strips are affine
hyperplanes. We therefore seek one partition for which every
hyperplane crosses cells of small total mass. This formulation
keeps the estimate uniform even when nearly all of the angular
mass lies in a narrow belt.
\begin{lemma}[A partition for affine hyperplanes]\label{cutting}
Let $\mu$ be an absolutely continuous probability measure on
$\sph^{m-1}$, and $0<\varepsilon<1/2$. There is a partition,
up to null sets, into at most $C_m\varepsilon^{-C_m}$ cells
such that for every affine hyperplane, cells meeting both
open half spaces have total measure at most $\varepsilon$.
\end{lemma}
We construct the partition in two steps. A finite sample detects
any pair of affine forms whose signs disagree on a set of
appreciable measure. The sign patterns on the sample then divide
the space of forms into polytopes. Only the forms at their
vertices are needed to partition the sphere.

\begin{proof}
Identify an affine form with its coefficients, $a(\phi)=a\cdot(\phi,1)$.
For $\gamma=\varepsilon/(2m+4)^2$ we seek a sample $S$ such that
\[
 D(a,b)=\{\phi:a(\phi)b(\phi)<0\},\qquad
 S\cap D(a,b)=\varnothing\ \Longrightarrow\ \mu(D(a,b))\le\gamma.
\]
On $N$ points the sign patterns of $a$, including zeros, are
faces of an arrangement of $N$ hyperplanes in $\R^{m+1}$.
The maximal number of full-dimensional regions in $\R^d$ satisfies
\[
 R_d(N)\le R_d(N-1)+R_{d-1}(N-1)
 \le\sum_{j=0}^d\binom Nj ,
\]
by counting the regions cut by the last hyperplane and using
$R_d(0)=R_0(N)=1$. For lower-dimensional faces choose at most
$m+1$ independent defining equations and apply the bound in their
intersection. The sign count is therefore polynomial in $N$,
as is the number of traces $S\cap D(a,b)$, bounded by its square.

Take independent samples $S,S'$ of size $N=\lceil C_m\varepsilon^{-2}\rceil$.
If $S$ misses some $D=D(a,b)$ with $\mu(D)>\gamma$, choose one
such $D$ using $S$ alone. For $C_m$ large, the binomial variance bound gives
\[
 \Pr\big\{\#(S'\cap D)<N\gamma/2\mid S\big\}
 \le \frac{4}{N\mu(D)}\le\frac12 .
\]
For measurability one may choose from a countable dense family
of forms. Almost surely the sample is in affine general position.
Each nonzero form has at most $m$ sample zeros with independent
evaluation vectors. Their signs can be perturbed to agree with
the other form, prescribing a common sign at shared zeros.
Strict signs persist, and the measures converge by absolute continuity.

Conditional on the combined sample, randomly split it into equal
halves. A trace of size $q$ lies entirely in the second half
with probability at most $2^{-q}$. Thus
\[
 \Pr\{\exists D:\mu(D)>\gamma,\ S\cap D=\varnothing\}
 \le 2 C_m'(2N+1)^{C_m'}2^{-N\gamma/2}<1
\]
for sufficiently large $C_m$. Fix a sample with the desired property.

Cut $[-1,1]^{m+1}$ by $a(\phi)=0$ for $\phi\in S$.
There are polynomially many vertices in $N$, since each is
determined by $m+1$ independent equations. Partition the sphere
by the strict signs of all nonzero vertex forms, omitting their
null sets. The same arrangement bound gives at most
$C_m\varepsilon^{-C_m}$ cells.

Normalize a test form $a$ to the cube. Eliminating affine
dependencies in a convex representation in one closed polytope gives
\[
 a=\sum_{j=1}^{q}\lambda_j a_j,\qquad
 q\le m+2,\quad \lambda_j\ge0,\quad\sum_j\lambda_j=1 ,
\]
where the $a_j$ are vertices. No pair disagrees strictly on $S$.
On a cell crossed by $a$, two nonzero vertices must have opposite
signs throughout that cell. Hence
\[
 \mu\left(\bigcup_{C\text{ crossed by }a} C\right)
 \le\sum_{i<j}\mu(D(a_i,a_j))
 \le\binom{m+2}{2}\gamma\le\varepsilon .\qedhere
\]
\end{proof}

The difference set of a cell records precisely the variation of
$\xi\cdot\phi$ within that cell. Averaging over its convex hull
therefore gives a smoothing operator whose multiplier is close
to one whenever this variation is small. The line average itself
supplies the remaining direction needed for the density bound.

\begin{lemma}[Smoothing along angular cells]\label{smoothvc}
Let $\nu_k\ne0$ and $P\ge1$. Up to sets of zero marginal
measure, the second sphere admits a partition into at most
$e^{C_m P}$ cells $\mathcal A$ of positive marginal mass.
There are probability convolutions $S_{\mathcal A,r}$ in $y$
such that for every $u\in L^2(\R^m)$ and $r\in\Z$,
\begin{equation}\label{vcerr}
 \int\|L_r^\phi (I-S_{\mathcal A(\phi),r})u\|_2^2\,d\nu_k
 \lesssim e^{-12P}\|u\|_2^2.
\end{equation}
For $\phi\in\mathcal A$, the convolution measure of
$L_r^\phi S_{\mathcal A,r}$ is dominated by a dimensional constant
times normalized Lebesgue measure on $2^{-r} C_m B_{\mathcal A}$, where
$B_{\mathcal A}=\overline{\operatorname{conv}}(\mathcal A\cup
(-\mathcal A))$. Its actual support has radius less than
$3\cdot2^{-r}$.
\end{lemma}
\begin{proof}
Apply Lemma~\ref{cutting} to the normalized second marginal
of $\nu_k$, omitting a zero layer. Take
$\varepsilon=e^{-80P}$. Write
$D_{\mathcal A}=\overline{\operatorname{conv}}(\mathcal A-\mathcal A)$
and smooth with normalized Lebesgue measure on
$2^{-r}D_{\mathcal A}/100$. Both bodies have interior since the
cell has positive surface measure. Fix $\xi$ and write
$\lambda(\phi)=2^{-r}\xi\cdot\phi$. The multipliers $m_L,m_S$
of $L_r^\phi,S_{\mathcal A,r}$ satisfy
\[
 |m_L|\lesssim (1+|\lambda(\phi)|)^{-1},\qquad
 |1-m_S|\lesssim\sup_{w\in D_{\mathcal A}}|2^{-r}\xi\cdot w|
       =\operatorname{osc}_{\mathcal A}\lambda
\]
by radial integration and the definition of $D_{\mathcal A}$.
Divide $[-e^{10P},e^{10P}]$ into $O(e^{20P})$ intervals of
length at most $e^{-10P}$. For $\xi\ne0$, the hyperplanes at all endpoints
cross cells of total normalized mass $O(e^{20P}\varepsilon)$.
On every uncut cell either $|\lambda|\ge e^{10P}$ throughout
or $\operatorname{osc}_{\mathcal A}\lambda\le e^{-10P}$.
Thus $|m_L(1-m_S)|\lesssim e^{-10P}$ there. By bounded total mass,
\[
 \int |m_L(1-m_S)|^2\,d\nu_k
 \lesssim e^{-20P}+e^{20P}\varepsilon\lesssim e^{-12P}.
\]
The error vanishes at $\xi=0$, so Plancherel gives \eqref{vcerr}.

For the density bound take $r=0$, $D=D_{\mathcal A}/100$ and
$\phi\in\mathcal A$. Put $a=\max\{t:t\phi\in D\}$.
By symmetry and convexity, every chord parallel to $\phi$ has
length at most $2a$. Thus the convolution density $K$ satisfies
\[
 K(y)=\frac1{|D|}\int_0^2\ii_D(y-t\phi)\,dt
 \le\frac{2\min(1,a)}{|D|}\lesssim_m\frac1{|B_{\mathcal A}|}.
\]
Indeed, $B_{\mathcal A}\subset[-\phi,\phi]+100D$ and the segment
is covered by $O(1+1/a)$ translates of $D$, so
$|B_{\mathcal A}|\lesssim_m(1+1/a)|D|$.
Finally, $\operatorname{supp} K\subset[0,2]\phi+D
\subset 3B_{\mathcal A}\cap(2.1\,\BB_m)$.
\end{proof}

\subsection*{The angular tree}
For fixed $k$ with $\nu_k\ne0$ use its second marginal.
A layer of zero mass contributes nothing.
Starting with the entire sphere, apply Lemma~\ref{cutting}
successively at levels $h=1,2,4,\ldots$ up to $C_2 k$.
At level $h$ use $\varepsilon=e^{-2000h}$ for the normalized
conditional measure on each preceding cell. Intersect each new
part with its parent and drop pieces of zero conditional measure.
Thus the cells are nested as sets. Denote the cell of
$\phi$ by $A_h(\phi)$, and write $B_A$ for the symmetric convex
body in Lemma~\ref{smoothvc}. The number of cells at level $h$
is at most $e^{C_m h}$ since the sum of the preceding levels
is at most $h$. Writing $S_{A_h(\phi),r}$ for the probability convolution of
Lemma~\ref{smoothvc}, define
\[
 K_{h,r}^\phi=L_r^\phi S_{A_h(\phi),r}.
\]
For $h\ge4$ write
\[
 A=A_{h/4}(\phi),\quad B=A_h(\phi),\quad
 \Delta_{h,r}^\phi=K_{h,r}^\phi-K_{h/2,r}^\phi.
\]
Let $\nu_k(A)$ denote the mass of $\phi\in A$ under $\nu_k$.
For each fixed $A$ we have the conditional estimate
\begin{equation}\label{nterror}
 \int_{\phi\in A}\|\Delta_{h,r}^\phi u\|_2^2\,d\nu_k
 \lesssim e^{-80h}\nu_k(A)\|u\|_2^2.
\end{equation}
To check the conditioning, take a cell $C$ at level $a/2$.
Use a mesh of spacing at most $e^{-100a}$ on
$[-e^{100a},e^{100a}]$ with $O(e^{200a})$ intervals.
Under the conditional probability on $C$, the crossed cells
have total mass $O(e^{200a}e^{-2000a})$. On the other cells
the multiplier error is $O(e^{-100a})$. Thus Plancherel gives
\[
 \int_{\phi\in C}\|(L_r^\phi-K_{a,r}^\phi)u\|_2^2\,d\nu_k
 \lesssim e^{-200a}\nu_k(C)\|u\|_2^2 .
\]
Take $a=h/2$ with $C=A$, then $a=h$ with $C$ running over
the children of $A$. The child masses sum to $\nu_k(A)$.
Subtracting the two approximations to the same line average
proves \eqref{nterror}. The grandparent is the smallest common
cell on which both conditional estimates are available.
We may restrict the left side to a smaller set of directions
while keeping $\nu_k(A)$ on the right and $u$ fixed.

\subsection*{Removing the error}
The upper bound $X/Y<e^{2P}$ explains why the last angular
resolution is chosen to be $P$. Squaring the source costs at
most $e^{2P}$ after division by $Y$. The smoothing error at
that resolution absorbs the loss, and the factor $Y$ on the
test side is controlled by \eqref{xdual}.

Use the positive line majorants on the nonnegative inputs
$z=z_{lrP}$. Replace $L_r^\phi z$ by $K_r^\phi z$,
where $K_r^\phi=K_{P,r}^\phi$ is the smoothed kernel
from the tree. At level $P$ we apply the proof of \eqref{vcerr} to the
conditional measure in each cell at level $P/2$, using the whole
sphere when $P=1$. Multiplication by the parent masses and
summation give \eqref{vcerr} for this choice of $K_r^\phi$.
For fixed $x$ localize to each matched $y$ cube $J$ of generation
$s$. At selected outputs in $J$, both kernels use only $z\ii_J$.
Thus \eqref{vcerr} gives
\[
 \int\!\!\int_{\{\sigma_r^y=1\}}
 \frac{|(L_r^\phi-K_r^\phi)z|^2}{Y}\,dx\,dy\,d\nu_k
 \lesssim e^{-12P}\int z^2/Y
 \lesssim e^{-10P}\int z .
\]
This uses constancy of $Y$ in $y$ on $J$ and $z\le e^{2P}Y$.
In the pairing move $L_l^\theta$ to the test side.
For fixed $P$ use Cauchy--Schwarz with \eqref{xdual} and sum the
last display with $\beta_k/k^2$ over $k,l,r$.
The resulting error is at most
$C e^{-5P}(\mathcal M |E|)^{1/2}$ by \eqref{newmass}.
Its sum over $P$ is harmless. The $x$ adjoint does not move
the $y$ output restriction.

For $P\ge2$ write $K_{P,r}^\phi$
as $K_{2,r}^\phi+\sum_{4\le h\le P}\Delta_{h,r}^\phi$.
For $P=1$ keep $K_{1,r}^\phi$. We call the first term in either
case the base term, indexed by $h=2$ or $h=1$. Thus $h\le P$
throughout. Each difference has two positive kernels of bounded
mass supported in the matched range. All uses of the telescoping
identity are before taking absolute values.

\section{Output estimates for the nested partitions}\label{sec:env}
For each angular cell we need one upper bound that works for
all $l$ and can be maximized over $r$. We first take the line
maximal function in $x$ and keep its integrable part above level
one. The remaining averages in $y$ use nested convex bodies.
We allow their centers to move within a fine output cube so that
a cutoff on their size will commute with averaging on that cube.

\subsection*{Envelopes constant at a fine output scale}
Choose a fixed integer $C_3>AK+10$ and put $b=r+C_3 k$.
At fixed $k,h$, for every cell $\mathcal A$ at any of the
available levels $h,h/2,h/4$, we construct a positive envelope
$H_{\alpha,r}$, where $\alpha$ specifies the level and the cell.
It is independent of $l$ and constant in $y$ on cubes of generation
$b$. For any one of these levels let $K^\phi$ be the corresponding
kernel and let $0\le z\le2 S_l E_t^y f$. We claim
\begin{align}
 \int L_l^\theta K^\phi z\,d\nu_k
      &\le C+\sum_\alpha H_{\alpha,r},\label{env1}\\
 \sum_\alpha\left\|\sup_r H_{\alpha,r}\right\|_{1,\infty}
      &\lesssim\mathcal M .\label{env2}
\end{align}
Here $\|h\|_{1,\infty}=\sup_{\lambda>0}\lambda
|\{|h|>\lambda\}|$.

Put $G^0_{k,\theta}=\sup_l L_l^\theta S_l f$. Commuting only
operators in distinct variables, we obtain
\[
 L_l^\theta K^\phi z\le
 2K^\phi E_t^y(L_l^\theta S_l f)\le 2K^\phi E_t^y G^0_{k,\theta}.
\]
The portion $G^0_{k,\theta}\le1$ costs a constant after integration.
By the box argument of Section~\ref{sec:base},
\[
 G_{\mathcal A}(x,y)=
 \int_{\phi\in\mathcal A} G^0_{k,\theta}
                \ii_{\{G^0_{k,\theta}>1\}}\,d\nu_k,\qquad
 \sum_{\mathcal A}\int G_{\mathcal A}\lesssim\mathcal M .
\]

By Lemma~\ref{smoothvc}, $K^\phi E_t^y$ is dominated by a
constant times normalized averaging over a translate of
\[
 B_r=2^{-r}B_{\mathcal A}+2^{-t}\mathbb B_m
\]
with a fixed dimensional dilation, where $\mathbb B_m$ is the
unit ball in $\R^m$. To check uniformity even for very thin
bodies, bound $E_t^y$ by ball averaging centered at its argument
and use the following elementary volume estimate for symmetric
convex bodies $U,V$, namely
\[
 |U+V|\,|U\cap V|\le 2^{2m}|U|\,|V|.
\]
For $x=(u+v)/2$ in $(U+V)/2$, the intersection
$U\cap(x-V)$ contains $u/2+(U\cap V)/2$. Integrate in $x$.
Conversely every such intersection has volume at most
$2^m|U\cap V|$ by taking differences from any one point.
These facts bound the density of the convolution as asserted.

Let $J_b(y)$ be the output cube containing $y$ and define
\[
 H_{\alpha,r}(x,y)=C\sup_{z\in J_b(y)}
    \av_{z+C_m B_r}G_{\mathcal A}(x,\cdot)
 \lesssim\av_{y+C_m' B_r}G_{\mathcal A}(x,\cdot).
\]
The center shift is absorbed since $b\ge t$. For almost every $x$,
the slice is integrable and the averages are continuous in $z$
by dominated convergence, since convex bodies have null boundaries.
A countable dense set of centers thus suffices. As $t=j+N$
is nondecreasing in $r$, the bodies are nested. Greedy selection
and triple dilations give
$\|\sup_r H_{\alpha,r}\|_{1,\infty}\lesssim\|G_{\mathcal A}\|_1$
uniformly in shape, proving \eqref{env1}--\eqref{env2}.

The same construction, with the fixed dilations chosen large
enough, also dominates the expression in \eqref{env1} with the
kernel replaced by averaging on a fixed dimensional dilation of
$2^{-r}B_{\mathcal A}$ in $y$ at the corresponding cell.
The part bounded by a constant in \eqref{env1} is bounded, more
precisely, by a constant times the total angular mass.

\subsection*{Heights of the envelopes}
Write $H_{khr}=\sum_\alpha H_{\alpha,r}$.
Since the sum uses at most three levels, we have
\begin{equation}\label{ntweak}
 \#\{\alpha\}\le e^{C h},\qquad
 \sum_\alpha\|\sup_r H_{\alpha,r}\|_{1,\infty}\lesssim\mathcal M.
\end{equation}
By disjointness at fixed $l,r$ the bound \eqref{env1} applies
also with $z=\sum_{P\ge h}z_{lrP}$ since the sum is dominated
by $2 S_l E_t^y f$. Write $H_\alpha=\sup_r H_{\alpha,r}$.
Discard the union of the sets
$\{\sup_r H_{\alpha,r}>h^2/\beta_k\}$ for every $k,h,\alpha$.
Its measure is $O(\mathcal M)$ by \eqref{ntweak}. Take $E$
off this set and $\mathcal E$. For $P\ge h$ put
\[
 \gamma_{khP}=\frac{e^{-h}}{P^2\beta_k}.
\]
We call $\{H_{khr}>\gamma_{khP}\}$ the intermediate region
because the largest cell contributions have already been excluded
from the test set. On its complement we project at two spatial
scales in $y$. On the intermediate region we will use angular
cancellation when $h$ and $P$ are comparable on a logarithmic scale.
On this region we have
\begin{equation}\label{ntmed}
 \sum_{l,r}\int (1+H_{khr})\ii_{\{H_{khr}>\gamma_{khP}\}}
                     v_{lr}^2
 \lesssim |E|+(h+\log(e+P))\mathcal M.
\end{equation}
Put $N_c=\#\{\alpha\}$, $\lambda=\gamma_{khP}/(2N_c)$ and
$\Lambda=h^2/\beta_k$. Terms at most $\lambda$ contribute at
most $\gamma_{khP}/2$, so on $E$ we have
\[
 H_{khr}\ii_{\{H_{khr}>\gamma_{khP}\}}
 \le 2\sum_\alpha H_\alpha\ii_{\{\lambda<H_\alpha\le\Lambda\}} .
\]
Use $\sum_{l,r}v_{lr}^2\le\ii_E$ and integrate \eqref{ntweak} to obtain
\[
 \sum_\alpha\int_{\{\lambda<H_\alpha\le\Lambda\}} H_\alpha
 \lesssim \big(1+\log(\Lambda/\lambda)\big)\mathcal M,
 \qquad \Lambda/\lambda=2N_ch^2 P^2 e^h .
\]
This gives \eqref{ntmed}. Using the threshold at $P=h^2$ gives the bound
$C(|E|+h\mathcal M)$ for the union over $h\le P\le h^2$,
since the threshold decreases with $P$.

\subsection*{The complementary region}
On the set where the envelope is small, the factor $\beta_k^{-1}$
in the threshold prevents a direct sum over $k$. We isolate a
range of martingale differences whose multiplicity over $k$ is
$O(1+P)$. At finer generations we use the constancy of the
source on much larger cubes. At coarser generations only the
first $d$ entropy increments from level $s$ enter. Choosing
$d/k\le e^{-6P}$ absorbs the possible factor $e^{2P}$ in the source.

For fixed $h\le P$ we can use the two positive terms of each
difference separately here. With $K^\phi$ either kernel,
or the positive base kernel, put
\[
 T=\sigma_l^x\sigma_r^y
       \int L_l^\theta K^\phi z_{lrP}\,d\nu_k,\qquad
 g=T\ii_{\{H_{khr}\le\gamma_{khP}\}} .
\]
The cutoff in $g$ is defined on all of space. Let
\[
 d=\lfloor k e^{-6P}\rfloor,\qquad a=s+d,\qquad
 \Pi_{r,k,P}=E_b^y-E_a^y .
\]
Here $d$ denotes a generation difference only in this argument.
Use the identity
\[
 g=(I-E_b^y)g+\Pi_{r,k,P}g+E_a^y g .
\]
The operator $I-E_b^y$ commutes with multiplication by all the
output masks of $g$, which are measurable at generation $b$
in $y$. Since $z=z_{lrP}$ is constant in $y$ on cubes of
generation $t$, for $|w|\le\sqrt m\,2^{-b}$ we have
\[
 \iint |z(x,y+w)-z(x,y)|\,dx\,dy\lesssim 2^{t-b}\int z .
\]
This follows by summing boundary strips of the fine cubes with
their constant values. Apply this translation estimate before
convolution, and bound mean oscillation on the output cubes by
integration in these displacements with density $C2^{mb}$.
It follows that $\|(I-E_b^y)g\|_1\lesssim 2^{-5k}\int z$.
Using $v_{lr}\le1$ and \eqref{newmass}, the pairing for this part,
summed over $k,l,r$, is at most
$C\sum_k\beta_k k2^{-5k}A_{kP}/P\lesssim \mathcal M/P$.

For the middle projection move $\Pi_{r,k,P}$ to $v_{lr}$ by
self-adjointness. In Cauchy--Schwarz the first squared factor
is $\sum_{k,l,r}(\beta_k/k^2)\int g\lesssim\mathcal M/P$.
Using $g\lesssim1+\gamma_{khP}$ and \eqref{over} below bounds the second by
\[
 C\sum_k\beta_k(1+\gamma_{khP})
              \sum_{l,r}\|\Pi_{r,k,P}v_{lr}\|_2^2
 \lesssim \big(1+(1+P)e^{-h}/P^2\big)|E|\lesssim |E| .
\]
For the constant term use $\sum_k\beta_k\lesssim1$.
For the other term fix $l,r,P$. Since $s=r-5$,
\[
 a\le u<b\quad\Longrightarrow\quad
 \frac{u-s+1}{C_3+5}\le k<(u-s+1)e^{6P}.
\]
This interval contains $O(1+P)$ powers of two. Orthogonality of
$D_u^y=E_{u+1}^y-E_u^y$ therefore gives
\begin{equation}\label{over}
 \sum_k\|\Pi_{r,k,P}v_{lr}\|_2^2
 =\sum_u\#\{k:a(k)\le u<b(k)\}\,\|D_u^y v_{lr}\|_2^2
 \lesssim (1+P)\|v_{lr}\|_2^2.
\end{equation}
Here $a(k),b(k)$ make the dependence on $k$ explicit.
This argument requires no measurability assumption on sums of
terms at finer scales.

\subsection*{The coarser projection}
At the coarse scale, the bound for $Y$ only applies on the
matched parent of the output. Averaging shifts the center of the
convolution and may move it to a point where the grid mask
vanishes. We therefore localize the source while the mask is
still present.

The nonnegative function $E_a^y g$ is bounded by $E_a^y T$.
Fix a test point $y$ and let $J$ be its cube of generation $s$. In computing
$E_a^y T$, the averaged output points that contribute all belong
to $J$ since $a\ge s$, and their own masks force the convolution
sources to be in $J$. Thus we can first replace $z$ by
$z\ii_J$ and then drop the $y$ output mask in this upper bound.

For this fixed $J$ let $\mathcal A_a$ be normalized averaging
on a ball of radius $3\sqrt m\,2^{-a}$ in $y$.
The resulting bound, keeping the $x$ output mask, is
\begin{equation}\label{lowdom}
 E_a^y T(x,y)\lesssim
 \sigma_l^x(x)\int L_l^\theta K^\phi\mathcal A_a
                   (\ii_J E_a^y z)(x,y)\,d\nu_k .
\end{equation}
In fact for each displacement of $K^\phi$ the translated
output cube is covered by the $a$-cubes that meet it,
all lying in the indicated ball about the translated point.
Integration over each full cube replaces $z\ii_J$ by
$\ii_J E_a^y z$. The constant in \eqref{lowdom} is dimensional.
In particular the right side is a positive integral of bounded
mass, before the angular integration. When integrated in the
output over all $J$, its total input mass is bounded by
$C\int z$, since $J$ appears as a restriction at the source also.

Split $\ii_J E_a^y z$ using $E_a^y X\le4Y$ and the complementary
condition. The averaging preserves the restriction $D_{lr}$
as $a\ge s$. On the first part \eqref{lowdom} is bounded by
$C\int L_l^\theta Y\,d\nu_k$ because the $y$ source remains
in $J$. Apply Cauchy--Schwarz for fixed $h,P$, with the two
weights $\beta_k/k^2$ and $\beta_k$. The bound on the integral
of the right side of \eqref{lowdom} and \eqref{newmass} control
the first squared factor by $C\mathcal M/P$. For the second,
\eqref{vcparent} gives $C|E|$ after summing against $v_{lr}^2$.

For the other part set
\[
 Z_{lrP}= E_a^y z\,\ii_{\{E_a^y X>4Y\}} .
\]
We claim at fixed $k,P$ that
\begin{equation}\label{early}
 k^{-2}\sum_{l,r}\int Z_{lrP}
      \lesssim (d/k)\mathcal M,\qquad Z_{lrP}\le e^{2P}Y .
\end{equation}
For the first assertion use $a\le t$ and
\[
 Z_{lrP}\lesssim D_{lr} H(S_l E_a^y F,S_l E_s^y F).
\]
Move $S_l$ outside by Jensen and integrate it out as in
the proof of \eqref{newmass}. For each fixed $l-p$ the sum in $l$ costs
at most $K$ by \eqref{disi}. Each $y$ entropy increment is
now counted at most $d$ times over all $r$ because $a=s+d$
and $s=r-5$. When $d=0$ the expression is zero.
This proves the first assertion after summing the $k$ offsets.
The pointwise bound uses $z\le e^{2P}Y$ and the constancy of
$Y$ at generation $s$.

For fixed $P$ use Cauchy--Schwarz in the positive integral
\eqref{lowdom}, with weights $1/(k^2Y)$ on $Z_{lrP}^2$ and
$Y$ on $v_{lr}^2$, retaining $\beta_k$ in both factors.
The first squared factor is bounded by
\[
 C\sum_k\beta_k e^{2P}(d/k)\mathcal M
             \lesssim e^{-4P}\mathcal M
\]
by integration of the positive kernels and \eqref{early}.
The other factor in the squared estimate is bounded by
$C|E|$ by \eqref{vcparent}, using again the same parent $J$.
The cost of this part is therefore at most
$C e^{-2P}\sqrt{\mathcal M|E|}$ at fixed $P,h$. There are at
most $C(1+\log P)$ choices of $h$ for each $P$. Summing the
three projection bounds over dyadic $P$ and these choices of $h$
costs $O(\mathcal M+\sqrt{\mathcal M|E|})$.

\subsection*{Terms estimated without spatial subdivision}
On the intermediate region a direct Cauchy--Schwarz estimate
for either positive kernel at fixed $k,h,P$ costs, including
the coefficient $\beta_k/k$, at most
\begin{equation}\label{direct}
 C\beta_k\sqrt{\frac{A_{kP}}{P}
       \left(|E|+(h+\log(e+P))\mathcal M\right)} .
\end{equation}
Use \eqref{newmass} for the first factor and \eqref{ntmed}
for the second. The estimate \eqref{direct} is summable for the base terms. It is also
summable over all $P>h^2$ with $h\ge4$.
Indeed $A_{kP}\lesssim\mathcal M$ and
$\sum_{P>h^2}(h/P)^{1/2}\lesssim h^{-1/2}$,
while $\sum_P(1+\log P)\sqrt{\log(e+P)/P}<\infty$ on dyadic
indices. It remains to consider only
\begin{equation}\label{nearset}
 h\ge4,\qquad P\in\mathcal N_h:=
 \{P:h\le P\le h^2,\ P\le C_2 k\}.
\end{equation}
This notation suppresses $k$.

\section{Grids adapted to a grandparent cell}\label{sec:grid}
To use \eqref{nterror} on a concentrated source, we will first
average that source on a fine grid. The grid must be common to
several directions, yet its cells must be small relative to the
smoothing body for each of them. We choose its shape using the
grandparent and its depth using the volume lost in passing to
a descendant. Along a direction these logarithmic losses telescope.

We work on \eqref{nearset}. Let $A,B$ be the cells of levels
$h/4,h$ used in \eqref{nterror}. Ignore cells $B$ with
$|B_B|< e^{-C_* k}$, choosing $C_*$ large and fixed.
In fact the cone of radii between zero and one over the cell
is contained in $B_B$, so the spherical measure of the cell
is at most $C_m|B_B|$. By $\|W_k\|_\infty\le 2^{4k}$ and the
number of cells, the omitted mass at each $k,h$ is at most
$C_m 2^{4k}\exp(C_m h-C_* k)=O(e^{-10k})$ upon choosing
$C_*>C_m C_2+4\log 2+10$.
This omission is made in each difference separately, on the
intermediate region only. By \eqref{newmass} and $v_{lr}\le1$
its cost at fixed $k,h,P$ is at most
$C\beta_k k e^{-10k}A_{kP}/P$, summable even including all
$h\le P\le C_2 k$.

For each remaining $B$ let $d=d(B)$ be the smallest power
of two at least
\[
 C_4\left(h+k e^{-h/16}+\log\frac{|B_A|}{|B_B|}\right),
\]
where $C_4$ is a sufficiently large dimensional constant.
The volume cutoff gives $d\le Ck$. Since also
$d\ge k e^{-h/16}$, the ratio of the extreme possible values
is at most $C e^{h/16}$. Hence there are at most $C(1+h)$
dyadic choices at fixed $k,h$. Along each fixed direction,
\begin{equation}\label{pathwidth}
 \sum_{h:\, A_h(\phi)\ {\rm retained},\ h\ge4}d(A_h(\phi))
                    \lesssim k .
\end{equation}
Write $\mathcal V_a=|B_{A_a(\phi)}|$. By nesting, if $H\ge4$ is the last
retained level, then
\[
 \sum_{4\le h\le H}\log\frac{\mathcal V_{h/4}}{\mathcal V_h}
 =\log\frac{\mathcal V_1 \mathcal V_2}{\mathcal V_{H/2}\mathcal V_H}\lesssim k
\]
by the volume cutoff. Also $\sum_{4\le h\le H}(h+k e^{-h/16})
\lesssim k$, which proves \eqref{pathwidth}.

\subsection*{The geometric comparison}
For a symmetric convex body $U$ of positive volume choose
a linear image of a cube comparable to $U$ with dimensional
constants. To see this, take $m$ vectors of $U$ maximizing
the absolute determinant. They span a parallelepiped containing
$U$ when their coefficients range from $-1$ to $1$, by replacing
one column at a time. The dilation by $1/m$ of this
parallelepiped lies in $U$ by convexity. Also, for symmetric
convex bodies $V\subset U$,
\[
 U\subset C_m (|U|/|V|)\,V .
\]
In the coordinates just chosen for $V$ the convex hull of the
inner cube and any point of $U$ has volume at least a dimensional
constant times the largest modulus of a coordinate of the point,
by taking a pyramid over a central section.

Use the coordinates for $B_A$ to place one linear image of the
standard dyadic grid in $y$ and write $Q_r$ for conditional
expectation in that grid at generation $r$. The cells at that
generation have volume comparable to $2^{-mr}|B_A|$ and differences
of points inside a cell belong to $C_m 2^{-r}B_A$.
The same grid is used for all $r$ and all descendants of $A$.
For a fixed group of descendants having the same $d$, the
cells of $Q_{r+d}$ have differences contained in
$\delta 2^{-r} B_B$ for every such $B$, where
$\delta\le c_m e^{-100h}$. This follows from the last inclusion
and our choice of $C_4$. The inclusion holds with the body of
the level $h/2$ cell as well.

The $L^2$ norm of the original source can be too large to use
in \eqref{nterror}. Replacing it by its fine averages introduces
a mean-zero error on each fine cube. The next lemma estimates
this error by the oscillation of the smoothed kernel, so that
only the averages of the absolute value enter the bound.

\begin{lemma}[Cancellation after fine averaging]\label{ntlocal}
For $u\in L^2(\R^m)$ independent of the direction within a fixed
group $A,d$, one has
\[
 \int_{\phi\in A:\,d(B)=d}\|\Delta_{h,r}^\phi u\|_{L^2_y}^2\,d\nu_k
 \lesssim e^{-60h}\nu_k(A)\|Q_{r+d}|u|\|_{L^2_y}^2 .
\]
The restriction always omits the discarded cells.
\end{lemma}
\begin{proof}
Apply \eqref{nterror} to $Q_{r+d}u$. For the error, scale to
$r=0$ and let $K$ be either positive kernel, with angular cell $C$.
Write $\ell_I$ for the image of Lebesgue measure on $I$ under
$t\mapsto t\phi$. Then
\[
 D=\overline{\operatorname{conv}}(C-C)/100,\qquad
 K=\ell_{[0,2]}*\frac{\ii_D}{|D|},\qquad
 \delta B_C\subset[-\delta,\delta]\phi+100\delta D.
\]
A shift along the segment changes its density only near the endpoints. A shift
in $100\delta D$ changes the indicator only near the boundary of
$D$. With $I_\delta=[-\delta,\delta]\cup[2-\delta,2+\delta]$
and $D_\pm=(1\pm100\delta)D$, we obtain
\[
 \mathcal O_\delta K(z):=\sup_{w\in\delta B_C}|K(z+w)-K(z)|
 \le\frac{(\ell_{I_\delta}*\ii_{D_+})(z)
       +(\ell_{[0,2]}*\ii_{D_+\setminus D_-})(z)}{|D|}.
\]
Hence $\|\mathcal O_\delta K\|_1\lesssim_m
\delta+(1+100\delta)^m-(1-100\delta)^m\lesssim_m\delta$.
The same bound holds for a fixed dimensional multiple of
$\delta$ if $c_m$ is small enough.
For a fine cube $Q$, write $u_Q=\av_Q u$ and $F_y(z)=K(y-z)$.
Subtracting the mean of $F_y$ on $Q$ yields
\[
 \begin{aligned}
 \left|\int_Q F_y(z)(u(z)-u_Q)\,dz\right|
 &\le \operatorname{osc}_Q(F_y)\int_Q|u|\\
 &\le 2\int_Q\mathcal O_\delta K(y-z)\,Q_d|u|(z)\,dz .
 \end{aligned}
\]
Indeed, every difference of points of $Q$ belongs to
$\delta B_C$, so $2\mathcal O_\delta K(y-z)$ dominates the
oscillation for every $z\in Q$. This is why the average of
$|u|$ on $Q$ suffices. Sum over $Q$ and restore the scale $r$.
Young's inequality gives
$O_m(\delta)\|Q_{r+d}|u|\|_2$ for the error at each direction.
The integral norm of the oscillation is unchanged by scaling.
Combining with \eqref{nterror} proves the lemma.
\end{proof}

\section{A subdivision of the source on the intermediate region}
We want to apply Lemma~\ref{ntlocal} wherever the fine average
can be bounded by a quantity already controlled at the output.
Two such quantities are available, the matched mean $Y_J$ and a
coarse average on the adapted grid. When the fine average exceeds
both by a factor $e^h$, it records a large increase on that grid.
We separate the values of $X$ into ranges of logarithmic length
$P$ so that every such increase can be measured on an interval
of length $3P$, independently of the size of $Y_J$.

Keep $k,h,P$ fixed as in \eqref{nearset}. Fix the $x$ source,
$l,r$, a grandparent $A$ and a group $d$ as above.
In the $y$ variable localize to a matched cube $J$ at generation
$s=r-5$. Outputs in $J$ with their prescribed masks use only
sources in $J$. Split the positive source $z=z_{lrP}$ as
\[
 z_{Jq}=z\ii_J\ii_{\{e^{qP}\le X<e^{(q+1)P}\}},
 \qquad U_{P,q}=U_P\ii_{\{e^{qP}\le X<e^{(q+1)P}\}},
 \qquad q\in\Z .
\]
Here $q$ is a local height index. In each $J$ at most two
indices have a nonzero $z_{Jq}$, since $Y=Y_J$ is constant
on $J$ and $P\le\log(X/Y)<2P$ on the support. We keep $U_{P,q}$
on all of space in $y$. It is independent of the position
of $r$ in its block.

Extend the scalar $Y_J$ constantly outside $J$ for this comparison. On each cell of $Q_{r+d}$ make the following selection,
for each $J,q$ with $z_{Jq}$ nonzero at this fixed $x$. The high cells satisfy
\begin{equation}\label{ntsplit}
 Q_{r+d} z_{Jq}>e^h (Y_J+Q_r U_{P,q}).
\end{equation}
Call the selected part of $z_{Jq}$ high, and its complement low.
The subpartition depends on $A,d$ but is independent of the
direction within the group. This permits the use of
Lemma~\ref{ntlocal} on the low part. In particular, $Q_{r+d}$ refines $Q_r$, so \eqref{ntsplit}
selects whole fine cells for each fixed $J,q$. Each restriction
of $z_{Jq}$ still vanishes outside $J$. At this stage the
intermediate-region cutoff acts only on the test and the two
kernels are still subtracted.

\subsection*{The low part}
Let $u$ denote the low part of $z_{Jq}$. Restrict it further
to a cell $R$ of $Q_r$ and denote the restriction by $u_R$.
Set $T_R=Y_J+(Q_r U_{P,q})|_R$. Then
\[
 \|Q_{r+d}u_R\|_2^2\le e^h T_R\int u_R .
\]
The $y$ output of $\Delta_{h,r}^\phi u_R$ is contained in a
fixed dilation $R^*$ of $R$ since the two supports lie in
$3\cdot2^{-r}B_A$. Retain the $y$ output restriction $J$
as well. At a fixed output $y$ the sets $R^*$ have bounded
overlap and
\[
 \sum_{R:\,y\in R^*}T_R
 \lesssim Y_J+\operatorname{avg}_{y+C_m 2^{-r}B_A} U_{P,q} .
\]
This uses only comparability of the cells with the body.

Restrict $v_{lr}$ to the intermediate region, writing $v'_{lr}$
for the result. The tests already include the grid masks.
Move $L_l^\theta$ onto $v'_{lr}$ and omit $\beta_k$ temporarily.
Restricting the output to $J\cap R^*$, apply Cauchy--Schwarz to
\[
 \frac{|\Delta_{h,r}^\phi u_R|}{k\sqrt{T_R}}\,
 \sqrt{T_R}\,\ii_{J\cap R^*}|(L_l^\theta)^*v'_{lr}|
\]
in space, in the directions of each group and over
$l,r,A,d,J,q,R$. The first factor has no output cutoff and
$u_R$ is fixed throughout the group. At fixed $x$,
Lemma~\ref{ntlocal} gives
\[
 \int_{\phi\in A:\,d(B)=d}
 \frac{\|\Delta_{h,r}^\phi u_R\|_{L_y^2}^2}{k^2 T_R}\,d\nu_k
 \lesssim \frac{e^{-59h}\nu_k(A)}{k^2}\int u_R\,dy ,
\]
using $\|Q_{r+d}u_R\|_2^2\le e^h T_R\int u_R\,dy$.
Since $\sum_{J,q,R}u_R\le z_{lrP}$ for each $A,d$, integration
in $x$ and summation bound the first squared factor by
\[
 C e^{-59h} k^{-2}\sum_{l,r,A,d}\nu_k(A)\int z_{lrP}
 \lesssim (1+h)e^{-59h} A_{kP}/P .
\]
Here we used \eqref{newmass} and the $O(1+h)$ choices of $d$
for each $A$.

For the second squared factor, the weight at the $y$ output is
bounded after summing in $J,q,R$ by
\[
 C\left(Y+\operatorname{avg}_{y+C_m2^{-r}B_A} U_P\right).
\]
Indeed $y\in J$ fixes $J$, with at most two relevant $q$,
and $\sum_q U_{P,q}=U_P$. The bound is uniform in $d$ and the
groups are disjoint in angle. By Jensen move the adjoint in
$x$ back onto this weight. The term involving $Y$ costs
\[
 C V_k,\qquad V_k=\sum_{l,r}\int v_{lr}^2
                         \int L_l^\theta Y\,d\nu_k,\qquad
 \sum_k\beta_k V_k\lesssim |E|
\]
by \eqref{vcparent}. The other term costs at most
$C(|E|+h\mathcal M)$ by the grandparent envelope in \eqref{ntweak},
the bound $U_P\le2S_l E_t^y f$, and \eqref{ntmed}.
Thus the low part at $k,h,P$ costs at most
\[
 C\beta_k e^{-20h}
       \sqrt{(A_{kP}/P)(V_k+|E|+h\mathcal M)} .
\]
Use $A_{kP}\lesssim\mathcal M$ and sum first over the
dyadic $P\ge h$ and then $h$. Cauchy--Schwarz in $k$ gives a
total cost at most $C(\mathcal M+\sqrt{\mathcal M|E|})$.

\section{Packing logarithmic intervals from different grids}
\label{pack}
At $P=h$, \eqref{direct} loses the gain from $h/P$. Summing
the separate bounds would require $\sum_P\sqrt{A_{kP}}$, while
\eqref{newmass} controls only $\sum_P A_{kP}$. We therefore sum
the squared source terms before taking a square root.

Each density increase gives an interval on the logarithmic axis
$[0,3P]$. Nearby generations may record the same increase several
times. We count these overlaps using the widths $d_h$ below.
Overlap across widely separated generations forces a drop in
density, which is rare in the measure $U(y)\,dy$. The grids
may have different axes and boundaries.
\begin{lemma}[Packing of density increments]\label{packlemma}
Let $\mathcal H=\{4,8,\ldots,2^N\}$, $N\ge2$, and let
$\mathcal R\subset\Z$ have at most $k$ elements, $k\ge1$.
For each $h\in\mathcal H$ let $Q^h_r$ denote expectation at
generation $r$ in a fixed invertible linear image of a dyadic
grid in $\R^m$. For integers $d_h\ge k e^{-h/16}$ put
\[
 a_h=\sum_{\substack{i\in\mathcal H\\ i\ge h}}
                   (h/i)^{1/2}d_i,\qquad
 L(h,i)=\sum_{\min(h,i)\le u\le\max(h,i)}d_u ,
\]
where $u$ runs through $\mathcal H$. Assume that whenever
$r-r'> C_5 L(h,i)$, any cell of $Q^h_r$ meeting a cell
$R$ of $Q^i_{r'+d_i}$ lies in its concentric dilate $C_6R$,
with fixed $C_5,C_6\ge1$.

For $b>0$, $P\ge1$ and $U\in L^1$ with $0\le U\le b e^{3P}$,
set $F_h(r,y)=\log^+(Q^h_r U(y)/b)$. Then
\begin{equation}\label{packineq}
 \int U(y)\sum_{h\in\mathcal H}\frac{h}{a_h}
    \sum_{r\in\mathcal R}
 \ii_{\{F_h(r+d_h,y)-F_h(r,y)>h\}}\,dy
 \lesssim_{m,C_5,C_6} P\int U .
\end{equation}
\end{lemma}

An interval selected at level $i$ can receive $O(L(h,i))$
contributions from level $h\le i$. The packing argument and
the output estimate in Section~\ref{finish} require, respectively,
\[
 \sum_{h\le i}\frac{hL(h,i)}{a_h}\lesssim i,
 \qquad
 \sum_h a_h\lesssim\sum_i d_i .
\]
The unweighted tail $\sum_{i\ge h}d_i$ would count each $d_i$
once per earlier level in the second sum. The factor $\sqrt{h/i}$
makes both geometric sums converge.

\begin{proof}
Write $d\mu=U\,dy$. Call a pair $(h,r)$ active at $y$ if
the indicated increment exceeds $h$. Give it the open interval
\[
 I_{h,r}(y)=
 \big(F_h(r,y)+h/4,\ F_h(r+d_h,y)-h/4\big)
 \subset [0,3P].
\]
Its length exceeds $h/2$. Removing $h/4$ from each end leaves
enough length for the disjoint selection below. It also forces
a quantitative drop in density when two intervals from widely
separated generations still intersect.

For fixed $h,r$ call the pair exceptional at $y$ if it is active
and there is an active $(i,r')$ with intersecting interval and
$r-r'>C_5 L(h,i)$. We claim
\begin{equation}\label{badmass}
 \mu\{y:(h,r)\ \text{exceptional}\}
            \lesssim P e^{-h/4}\mu(\R^m).
\end{equation}
Fix $i$ and put $t=\lceil F_h(r,y)\rceil\in[0,3P+1]$.
The overlap of the two trimmed intervals gives
\[
 F_i(r'+d_i,y)>F_h(r,y)+(h+i)/4>t-1+(h+i)/4>0 .
\]
Consequently,
\[
 Q^h_r U(y)\le b e^t,\qquad
 Q^i_{r'+d_i}U(y)>b e^{t-1+(h+i)/4}.
\]

Keep $h,r,i,t$ fixed. In the $i$ grid take the maximal cells $R$
satisfying the second inequality, considering together all generations
$r'+d_i$ with $r'\in\mathcal R$ and $r-r'>C_5L(h,i)$.
This order of selection avoids a factor $\#\mathcal R$.
The eligible generations form a finite set, so every witness
is contained in a maximal cell and the latter cells are disjoint.
In particular,
\[
 \sum_R |R|\le b^{-1} e^{1-t-(h+i)/4}\int U .
\]
Each contributing cell $Q$ of the $h$ grid at generation $r$
meets one such $R$. The generation of this maximal $R$ still
satisfies the required separation, hence $Q\subset C_6R$.
Since $Q^h_r U\le be^t$ on all of $Q$, disjointness at generation
$r$ gives
\[
 \sum_Q\mu(Q)\le be^t\sum_Q|Q|
 \le be^t C_6^m\sum_R |R|
 \le C_6^m e^{1-(h+i)/4}\int U .
\]
No disjointness of the dilates is needed. Summing over $t$ and
then $i$ proves \eqref{badmass}. In particular the full exceptional
cost in \eqref{packineq} is at most
\[
 C P\left(\int U\right)\sum_h \frac{k h}{a_h} e^{-h/4}
 \le C P\left(\int U\right)\sum_h h e^{-3h/16}\lesssim P\int U .
\]

Fix $y$ and keep only nonexceptional active pairs. By the
definition of exceptionality applied to the larger generation,
\[
 I_{h,r}\cap I_{i,r'}\ne\varnothing
 \quad\Longrightarrow\quad |r-r'|\le C_5L(h,i).
\]
Process the pairs in decreasing order of $h$, breaking ties
arbitrarily. Select each interval disjoint from those already
selected. Assign every other interval to a selected one it meets
and each selected interval to itself.

Write $\mathcal S_y$ for the selected pairs and
$(h,r)\mapsto(i,r')$ for this assignment. The ordering ensures
$h\le i$, regardless of the actual lengths. For each fixed
$(i,r')\in\mathcal S_y$ and $h\le i$,
\[
 \#\{r:(h,r)\mapsto(i,r')\}\le 1+2C_5L(h,i),\qquad
 a_h\ge\sqrt{h/i}\,L(h,i).
\]
Since the indices $h$ are dyadic and $|I_{i,r'}|>i/2$,
\[
 \sum_{(h,r)\mapsto(i,r')}\frac{h}{a_h}
 \lesssim \sum_{h\le i}\frac{hL(h,i)}{a_h}
 \le \sum_{h\le i}\sqrt{hi}\lesssim i\le2|I_{i,r'}|.
\]
Disjointness gives $\sum_{(i,r')\in\mathcal S_y}|I_{i,r'}|\le3P$.
Integrating in $d\mu$ and adding the exceptional contribution
proves \eqref{packineq}.
\end{proof}

\subsection*{Choice of weights before angular integration}
For $4\le h\le C_2 k$ write $d_h(\phi)=d(B)$ at the level $h$
cell of $\phi$. At levels where this cell was discarded, define
$d_h(\phi)$ by the same formula with the logarithmic volume
ratio replaced by zero. Define
\begin{equation}\label{weights}
 a_h(\phi)=\sum_{h\le i\le C_2 k}(h/i)^{1/2}d_i(\phi),\qquad
 w_h=a_h/k,\qquad
 m_{kh}=\int w_h(\phi)\,d\nu_k.
\end{equation}
In this and the following displays the angular resolutions
$h,i$ are dyadic and the dependence of $w_h$ on $k$ is suppressed.
For $\nu_k$-almost every direction,
\begin{equation}\label{weightbound}
 e^{-h/16}\le w_h,\qquad
 \sum_h w_h\lesssim1,\qquad \sum_h m_{kh}\lesssim1 .
\end{equation}
The extension preserves \eqref{pathwidth} since
$\sum_{4\le h\le C_2k}(h+k e^{-h/16})\lesssim k$.
Now $w_h\ge d_h/k\ge e^{-h/16}$ and
\[
 \sum_h w_h=\frac1k\sum_i d_i\sum_{h\le i}\sqrt{h/i}
 \lesssim\frac1k\sum_i d_i\lesssim1 .
\]
Integration against $d\nu_k$ gives the last bound in \eqref{weightbound}.

For fixed $\phi$ the retained indices form an initial segment
$\mathcal H$ of the angular resolutions. For $h$ in this
segment take $Q^h$ to be the grid of the grandparent
$A_{h/4}(\phi)$ in Section~\ref{sec:grid}. We verify the
containment hypothesis of Lemma~\ref{packlemma}. Put
$V_h=B_{A_{h/4}(\phi)}$. For successive retained levels
$V_{2h}\subset V_h$ and
\[
 \log(|V_h|/|V_{2h}|)
 \le \log(|V_h|/|B_{A_h(\phi)}|)\le d_h/C_4.
\]
Thus $V_h\subset C_m\exp(L(h,i)/C_4)V_i$ for $h<i$
by telescoping the volume ratios before applying the geometric
comparison of Section~\ref{sec:grid}. For $h\ge i$ this follows
from nesting alone. The comparison of bodies is made only once,
so its dimensional constant does not accumulate along the path.
Take $C_5>1+1/(C_4\log 2)$. If $r-r'>C_5 L(h,i)$, then
$d_i\le L(h,i)$ gives
\[
 2^{-(r-r'-d_i)}\exp(L(h,i)/C_4)\le1,\qquad
 2^{-r} V_h\subset C_m\,2^{-r'-d_i}V_i .
\]
If cells $Q,R$ of the respective grids meet at $z$, then
\[
 Q\subset z+C_m2^{-r}V_h
 \subset z+C'_m2^{-r'-d_i}V_i\subset C_6R
\]
by comparability of the grid cells with the corresponding bodies.
Extending the sum defining $a_h$ beyond the retained segment
only increases the denominator in \eqref{packineq}.

\subsection*{A simultaneous bound at the source}
Write $z^{\rm hi}_{lrP,h,\phi}$ for the sum over $J,q$ of the
high restrictions of $z_{lrP}$ in \eqref{ntsplit}, set equal to
zero for discarded directions at that level. We claim
\begin{equation}\label{mainpack}
 \sum_{k,h}\frac{\beta_k}{k^2}
 \sum_{P\in\mathcal N_h}\sum_{l,r}
 \int\!\!\int \frac{h}{w_h(\phi)}
           z^{\rm hi}_{lrP,h,\phi}(x,y)\,dx\,dy\,d\nu_k
 \lesssim \mathcal M .
\end{equation}
Fix $k,l$, a block $j$ of $r$ indices, $x,\phi,P$ and the
height index $q$. We may assume the retained segment is nonempty.
Use $U=U_{P,q}$ and $b=b_q=e^{(q-2)P}$ in Lemma~\ref{packlemma}.
These data do not depend on $r$ within the block or on $h$.
We have $0\le U_{P,q}\le e^{(q+1)P}=b_q e^{3P}$.
If $z_{Jq}$ is nonzero, $Y_J\ge b_q$ since
$P\le\log(X/Y_J)<2P$ on its support.
On any selected cell in \eqref{ntsplit},
\[
 Q^h_{r+d_h}U_{P,q}\ge Q^h_{r+d_h}z_{Jq}>
       e^h\max\big\{b_q,Q^h_r U_{P,q}\big\}.
\]
Dividing by $b_q$ and taking logarithms gives the active
increment, including when $Q^h_r U_{P,q}<b_q$. With $F_h$
formed from $U_{P,q},b_q$, we therefore have
\[
 \sum_J z_{Jq}^{\rm hi}
 \le U_{P,q}\,\ii_{\{F_h(r+d_h,\cdot)-F_h(r,\cdot)>h\}} .
\]
Indeed, the original functions on the left retain the disjoint
restrictions $\ii_J$, even if a cell of the adapted grid crosses
several $J$. The function on the right uses the same $U_{P,q}$
for every $J$. Apply \eqref{packineq} to the at most $k$ generations
in this block and sum over $q$, using $\sum_q U_{P,q}=U_P$.
We obtain
\[
 \sum_{h:\,P\in\mathcal N_h}\frac{h}{a_h(\phi)}
   \sum_{r\ {\rm in\ block}\ j}\int z^{\rm hi}_{lrP,h,\phi}\,dy
 \lesssim P\int U_P\,dy .
\]
The restriction $P\in\mathcal N_h$ only removes nonnegative
terms. Multiply by $\beta_k/k$ and integrate in $x$ and angle.
The two normalizations are
\[
 \frac{\beta_k}{k}\frac{h}{a_h(\phi)}
 =\frac{\beta_k h}{k^2 w_h(\phi)},\qquad
 \frac{\beta_k P}{k}\sum_{l,j}\int U_P=\beta_k A_{kP}.
\]
Since $\nu_k$ has mass at most four, the sum is bounded by
$C\sum_k\beta_k\sum_P A_{kP}\lesssim\mathcal M$ by \eqref{newmass}.
This proves \eqref{mainpack}. In particular, we apply the packing
lemma with the widths of a single direction before integrating
in angle.

\section{The weighted output bound and the endpoint estimate}
\label{finish}
The source bound \eqref{mainpack} determines the weight needed on
the test side. The two factors in Cauchy--Schwarz must recover
$\beta_k/k$, so the test square carries $\beta_k w_h/h$.
The factor $1/h$ pays for integrating a weak type bound over a
range of heights whose logarithmic length is $O(h)$. To sum the
remaining estimates in $h$ we must keep the angular mass $m_{kh}$
throughout this integration.

Let $K^\phi$ stand for either $K_{h,r}^\phi$ or $K_{h/2,r}^\phi$
in $\Delta_{h,r}^\phi$. Put
\[
 T_{lrkhP}=\sigma_l^x\sigma_r^y
   \int L_l^\theta K^\phi z^{\rm hi}_{lrP,h,\phi}\,
                                  w_h(\phi)\,d\nu_k .
\]
We prove the estimate dual to \eqref{mainpack},
\begin{equation}\label{testpack}
 \sum_{k,h}\frac{\beta_k}{h}
 \sum_{P\in\mathcal N_h}\sum_{l,r}
 \int T_{lrkhP}\ii_{\{H_{khr}>\gamma_{khP}\}}v_{lr}^2
  \lesssim |E|+\mathcal M .
\end{equation}

\subsection*{Weighted envelopes}
Use exactly the cells, shapes, dilations and functions of
Section~\ref{sec:env}, replacing $d\nu_k$ in the cell integrals
by $w_h\,d\nu_k$. The weight is used at all three levels
$h,h/2,h/4$ for this fixed $h$. There is no requirement that
it be constant on their cells. Denote the new envelopes by
$H_{\alpha,r}^w$ and their sum by $H^w_{khr}$, and put
$H^w_\alpha=\sup_r H_{\alpha,r}^w$.
The proof of \eqref{ntweak} gives
\begin{equation}\label{weightedweak}
 \sum_\alpha\|H^w_\alpha\|_{1,\infty}
       \lesssim m_{kh}\mathcal M,\qquad
 e^{-h/16}H_{\alpha,r}\le H^w_{\alpha,r}\le C H_{\alpha,r}.
\end{equation}
Indeed, the input to the cell average is now
\[
 G^w_{\mathcal A}=
 \int_{\phi\in\mathcal A}G^0_{k,\theta}
 \ii_{\{G^0_{k,\theta}>1\}}w_h(\phi)\,d\nu_k .
\]
At each of the three levels, Tonelli and Section~\ref{sec:base} give
\[
 \sum_{\mathcal A}\int G^w_{\mathcal A}
 =\int w_h(\phi)
       \left(\iint_{\{G^0_{k,\theta}>1\}}G^0_{k,\theta}\,dx\,dy\right)
       d\nu_k
 \lesssim m_{kh}\mathcal M .
\]
The same covering argument proves the weak estimate in
\eqref{weightedweak}. Positivity and \eqref{weightbound} give the
comparisons, including after taking the supremum over centers.

At fixed $k,h,l,r,\phi$ the ranges of $X/Y$ are disjoint in $P$.
Both positive kernels are independent of $P$, so
\[
 \sum_{P\in\mathcal N_h} z^{\rm hi}_{lrP,h,\phi}
 \le 2 S_l E_t^y f
 \quad\Longrightarrow\quad
 \sum_{P\in\mathcal N_h} T_{lrkhP}\lesssim m_{kh}+H^w_{khr}.
\]
Here $m_{kh}$ accounts for $G^0_{k,\theta}\le1$.
We use disjointness at the source and positivity at the output.
Indeed, with $\mathcal I_P=\{H_{khr}>\gamma_{khP}\}$ and
$\mathcal I=\bigcup_{P\in\mathcal N_h}\mathcal I_P$,
\[
 \sum_{P\in\mathcal N_h} T_{lrkhP}\ii_{\mathcal I_P}
 \le \ii_{\mathcal I}\sum_{P\in\mathcal N_h}T_{lrkhP}
 \lesssim \ii_{\mathcal I}(m_{kh}+H^w_{khr}).
\]
On $\mathcal I$, the bound $P\le h^2$ and \eqref{weightedweak} give
\[
 H^w_{khr}\ge e^{-h/16}H_{khr}>
       \frac{e^{-17h/16}}{h^4\beta_k}=:\gamma^*_{kh}.
\]
On $E$ the unweighted exceptional set gives
$H_\alpha^w\le C h^2/\beta_k$ for every $\alpha$.
As in Section~\ref{sec:env}, let $N_c$ count the cell terms.
With $a=\gamma^*_{kh}/(2N_c)$ and $B=Ch^2/\beta_k$, terms at most
$a$ contribute at most $\gamma^*_{kh}/2$. Thus on $\mathcal I$,
\[
 H^w_{khr}\le 2\sum_\alpha H^w_\alpha\ii_{\{H^w_\alpha>a\}} .
\]
The right side is independent of $l,r$. For $0\le H\le B$ on $E$,
the distribution formula yields
\[
 \int_E H\ii_{\{H>a\}}\le
 (1+\log^+(B/a))\|H\|_{1,\infty}.
\]
Here $B/a=2C N_c h^6 e^{17h/16}$, so the logarithmic loss is
$O(h)$ by \eqref{ntweak}, uniformly in $\beta_k$.
We can now sum $v_{lr}^2$ first and apply \eqref{weightedweak}
cell by cell. Together with the constant term $C m_{kh}$ this gives
\[
 \sum_{P\in\mathcal N_h}\sum_{l,r}
 \int T_{lrkhP}\ii_{\{H_{khr}>\gamma_{khP}\}}v_{lr}^2
 \lesssim m_{kh}(|E|+h\mathcal M).
\]
Multiply by $\beta_k/h$ and use \eqref{weightbound} to
obtain \eqref{testpack}.

\subsection*{The last pairing}
Use Cauchy--Schwarz in the positive convolution integrals and
in all indices, with the splitting
\[
 \frac{\beta_k}{k}
 =\left(\frac{\beta_k h}{k^2 w_h(\phi)}\right)^{1/2}
  \left(\frac{\beta_k w_h(\phi)}{h}\right)^{1/2}.
\]
For either positive kernel let $\mathcal B_K$ denote its high
pairing on the intermediate region. Write $z^+=z^{\rm hi}_{lrP,h,\phi}$
and $\chi=\sigma_l^x\sigma_r^y\ii_{\{H_{khr}>\gamma_{khP}\}}$.
Summing over $k,h,l,r$ and $P\in\mathcal N_h$, we obtain
\[
 \begin{aligned}
 |\mathcal B_K|^2
 &\le \left(\sum\frac{\beta_k h}{k^2}
    \iint \frac{L_l^\theta K^\phi z^+}{w_h(\phi)}
        \,dx\,dy\,d\nu_k\right)\\
 &\quad{}\times\left(\sum\frac{\beta_k}{h}
    \iint w_h(\phi)(L_l^\theta K^\phi z^+)
         \chi v_{lr}^2\,dx\,dy\,d\nu_k\right).
 \end{aligned}
\]
Both output restrictions are kept in the second factor since
$\chi^2=\chi$. In the first, $w_h$ is independent of space and
integration of the kernels costs only their bounded masses.
Thus \eqref{mainpack} bounds the first factor by $C\mathcal M$.
The second is exactly the left side of \eqref{testpack}.
Adding the bounds for both kernels costs at most
$C\sqrt{\mathcal M(|E|+\mathcal M)}$.
The order matters here. The directional weights enter only
after the low part has been estimated, so they never affect
the conditional estimate in Lemma~\ref{ntlocal}.

\begin{proof}[Conclusion of the proof of Proposition~\ref{positive}]
The low part from Section~13 costs
$O(\mathcal M+\sqrt{\mathcal M|E|})$, as do the direct estimates
\eqref{direct}, the three pieces of the output decomposition in
Section~11, the cells of small volume omitted in
Section~\ref{sec:grid}, and the smoothing error in Section~10.
Adding the high part just estimated gives \eqref{target}, since
$\sqrt{\mathcal M(|E|+\mathcal M)}
 \le \mathcal M+\sqrt{\mathcal M|E|}$.
\end{proof}

\begin{proof}[Completion of the proof of Theorem~\ref{endpoint}]
Fix one grid pair, orientation and term. Let $\omega_l^x,\omega_r^y$
be the original disjoint grid choices of Section~\ref{annuli},
so $\omega_l^x\le\sigma_l^x$ and $\omega_r^y\le\sigma_r^y$.
Write $\mathcal F$ for the union of exceptional sets used in
Proposition~\ref{positive}. For finite ranges put
\[
 G_{lr}=\ii_{\mathcal F^c}\omega_l^x\omega_r^y
     \sum_{k,P}\frac{\beta_k}{k}
         \int L_l^\theta L_r^\phi z_{lrP}\,d\nu_k .
\]
For $\lambda_0>0$ take a finite-measure subset $E$ of
$\{\|G\|_{\ell^2}>\lambda_0\}$. Set $v_{lr}=G_{lr}/\|G\|_{\ell^2}$
on $E$ and zero elsewhere. The masks ensure admissibility and
$\sum_{l,r}v_{lr}^2=\ii_E$. By Proposition~\ref{positive} and
Young's inequality,
\[
 \lambda_0|E|\le\int_E\|G\|_{\ell^2}
 \le C(\mathcal M+\sqrt{\mathcal M|E|})
 \le \tfrac12\lambda_0|E|+C_{\lambda_0}\mathcal M .
\]
Exhaustion gives $|\{\|G\|_{\ell^2}>\lambda_0\}|
\lesssim_{\lambda_0}\mathcal M$. The exceptional sets have
measure $O(\mathcal M)$. Splitting the threshold among the
finitely many terms, grids and orientations proves \eqref{goalres}.
Theorem~\ref{main} then gives the bound for finite arrays.

For bounded compactly supported $f$, first sum the angular layers
in $L^1(d\sigma)$ on a finite annular range, then increase the
range and use \eqref{compare}. For general $f\ge0$ with
$\mathcal M<\infty$, let $f_N=\min(f,N)\ii_{\{|(x,y)|\le N\}}$.
Since $f\in L^1$, Fubini gives
\[
 \|F^{|\Omega|}_{t,s} f\|_1
 =\area\|\Omega\|_{L^1(d\sigma)}\|f\|_1 .
\]
Thus $F_{t,s}^{\Omega} f_N\to F_{t,s}^{\Omega} f$ almost everywhere
in space and radii by dominated convergence. Fatou's lemma in
the radii and then in space gives
\[
 \mu_\Omega f\le\liminf_N\mu_\Omega f_N,\qquad
 \Dlevel(1)\le\liminf_N D_{\Omega,f_N}(1)\lesssim\mathcal M .
\]
The argument works at any fixed positive level. For complex
$f$, test the positive and negative parts of each component at
one quarter of the level. Subadditivity and
$\Phi(4u)\lesssim\Phi(u)$ give \eqref{original} after rescaling.
\end{proof}

\section{The limiting distribution and the input logarithm}\label{limsec}
We prove Theorem~\ref{limit}. The factor $1/2$ in \eqref{exact}
comes from the $L^2$ norm in the two radius variables. The factor
$1/(nm)$ comes from the change of spatial variables in polar
coordinates. We keep both constants in the calculation.

\subsection{The region where both spatial radii are large}
First suppose that $\Omega$ is smooth and satisfies \eqref{can},
and that $f\in C_c^\infty(\R^{n+m})$. Take $L\ge1$ such that
$f$ is supported in $L\BB_n\times L\BB_m$, where $\BB_d$ is
the unit ball in $\R^d$. Write $M_f=\int f$, $x=r\theta$,
$y=R\phi$. For $r,R>2L$ and $a,b>0$ change variables
$t=ra$, $s=Rb$ in \eqref{mudef}. With
$u=\theta-z/r$ and $v=\phi-w/R$ we obtain
\begin{equation}\label{rescaleA}
 r^nR^m F^\Omega_{ra,Rb}f(r\theta,R\phi)
 =\frac1{ab}\iint
  \frac{\Omega(u',v')\,f(z,w)}
       {|u|^{n-1}|v|^{m-1}}
        \ii_{\{|u|\le a,\ |v|\le b\}}\,dz\,dw .
\end{equation}
The right side of \eqref{rescaleA} is bounded in modulus by
$C_{f,\Omega}\ii_{\{a,b\ge1/2\}}/(ab)$. As $\min(r,R)\to\infty$,
for $a,b\ne1$ it converges to
$M_f\Omega(\theta,\phi)\ii_{\{a>1,\ b>1\}}/(ab)$.
The majorant is square integrable for $da\,db/(ab)$.
Hence, for each $(\theta,\phi)$,
\begin{equation}\label{radlim}
 W_{r,R}(\theta,\phi):=r^nR^m\mu_\Omega f(r\theta,R\phi)
 \longrightarrow \tfrac12|M_f\Omega(\theta,\phi)|,
 \qquad 0\le W_{r,R}\le C_{f,\Omega}.
\end{equation}
Indeed the squared norm of
$\ii_{\{a>1,\ b>1\}}/(ab)$ is $(\int_1^\infty a^{-3}\,da)^2=1/4$.

The main term of the level set is governed by the product
$r^nR^m$. Fixing that product leaves a range of possible ratios
of the two radii. In the variables below, $z$ fixes the scaled
product and $\tau$ records the relative size of the first radius.
The limiting interval $0<\tau<1$ accounts for the logarithm.

Let $D^{\rm far}(\lambda)$ denote the portion of $\Dlevel(\lambda)$
in $r,R>2L$. In polar coordinates put $p=r^n$, $q=R^m$.
For $0<\lambda<1$ use a second change of variables
\[
 p=\lambda^{-\tau},\qquad q=z\lambda^{\tau-1},\qquad
 dp\,dq=\frac{\log(1/\lambda)}{\lambda}\,d\tau\,dz ,
 \qquad (\tau,z)\in\R\times(0,\infty).
\]
Thus
\begin{equation}\label{logchange}
 \frac{\lambda D^{\rm far}(\lambda)}{\log(1/\lambda)}
 =\frac{\area}{nm}\int_{\PP}
 \int_{\R}\int_0^\infty
  \ii_{\{p>(2L)^n,\ q>(2L)^m\}}\,
  \ii_{\{W_{p^{1/n},q^{1/m}}(\theta,\phi)>z\}}\,
       dz\,d\tau\,d\sigma .
\end{equation}
Extend $W$ by zero off the far region. For small $\lambda$ the
integrand in \eqref{logchange} is supported in
$0<z\le C_{f,\Omega}$ and $0<\tau<2$, since $q=z\lambda^{\tau-1}>(2L)^m$.
For fixed $z>0$,
\[
 0<\tau<1\ \Longrightarrow\ \min(p,q)\to\infty,\qquad
 \tau>1\ \Longrightarrow\ q\to0 .
\]
By \eqref{radlim} the integrand tends almost everywhere to
$\ii_{(0,1)}(\tau)\ii_{\{0<z<|M_f\Omega(\theta,\phi)|/2\}}$.
Dominated convergence gives the right side of \eqref{exact}.

\subsection{The two remaining strips}
If only one spatial radius is large, there is no longer a
logarithmic range of ratios. Decay in that radius will suffice,
provided the square integral in the other radius is finite.
Separate cancellation gives the required integrability near zero.

Suppose $|x|\le2L$ and $R=|y|>2L$. In \eqref{Fdef} the
$v$ integration is supported where $|v-y|\le L$ and hence
$|v|\ge R-L$. For $t\le1$ use the first cancellation in
\eqref{can} to subtract $f(x,y-v)$ in the $u$ integral.
The difference has modulus at most $C_f|u|$, giving a bound
$C_{f,\Omega}t$ after division by $t$. For $t>1$ the support
of $f$ restricts $|u|$ to at most $3L$, giving a bound
$C_{f,\Omega,L}/t$. Consequently
\[
 |F^\Omega_{t,s}f(x,y)|
 \lesssim_{f,\Omega,L}
  \min(t,t^{-1})\,R^{1-m}s^{-1}\ii_{\{s\ge R-L\}} .
\]
Taking the square norm yields
\[
 \mu_\Omega f(x,y)\lesssim_{f,\Omega,L}
 R^{1-m}\left(\int_0^\infty\min(t^2,t^{-2})\,\frac{dt}{t}
                \int_{R-L}^\infty\frac{ds}{s^3}\right)^{1/2}
 \lesssim R^{-m}.
\]
Both strips thus contribute $O_{f,\Omega,L}(\lambda^{-1})$
by symmetry, and the remaining bounded region has finite measure.
After normalization these terms tend to zero, proving
\eqref{exact} for smooth data.

\subsection{Approximation in both arguments}
The pointwise majorant used in \eqref{radlim} depends on the
smooth kernel. To pass to rough kernels we compare distribution
functions instead. For each fixed approximation error, the
normalization in \eqref{exact} removes the input logarithm from
the endpoint bound in the limit. This will allow us to approximate
$f$ in $L^1$ once each error has finite modular.

For any separately cancelling $\Theta\in L\log L(\PP)$ and
$g\in L\log L(\XX)$, Theorem~\ref{endpoint} gives, for $\delta>0$,
\begin{equation}\label{distapprox}
 \limsup_{\lambda\to0^+}
 \frac{\lambda}{\log(1/\lambda)}
 |\{\mu_\Theta g>\delta\lambda\}|
 \le \frac{C_{n,m}}{\delta}\olnorm{\Theta}\|g\|_1 .
\end{equation}
Indeed for $u\ge0$ and $0<\lambda<e^{-1}$,
\[
 \frac{\lambda\Phi(u/\lambda)}{\log(1/\lambda)}
 \le u(2+\log^+u),\qquad
 \lim_{\lambda\to0^+}\frac{\lambda\Phi(u/\lambda)}{\log(1/\lambda)}
 =u .
\]
Use dominated convergence with $u=\olnorm{\Theta}|g|/\delta$.

To obtain smooth approximations, first truncate $\Omega$ in
modulus. For each $\epsilon>0$, doubling of $\Phi$ gives
$\int_{\{|\Omega|>N\}}\Phi(|\Omega|/\epsilon)\,d\sigma\to0$.
Approximate each truncation in $L^2(d\sigma)$ by smooth functions.
Since $\Phi(u)\lesssim u+u^2$, a diagonal choice gives smooth
$g_j$ with $\olnorm{g_j-\Omega}\to0$. By \eqref{can} and Jensen,
\[
 \Omega_j=(I-P_\theta)(I-P_\phi)g_j,\qquad
 \olnorm{\Omega_j-\Omega}\le4\olnorm{g_j-\Omega}\to0.
\]
Choose $f_j\in C_c^\infty$ with $\|f_j-f\|_1\to0$.
For each fixed $j$, $\int\Phi(|f-f_j|)<\infty$ by doubling.
We take the limit in $\lambda$ first.

Linearity of the averages and the reverse triangle inequality give
\[
 |\mu_\Omega f-\mu_{\Omega_j}f_j|
 \le \mu_{\Omega-\Omega_j}f+\mu_{\Omega_j}(f-f_j)=:E_j .
\]
The norms $\olnorm{\Omega_j}$ are bounded, so \eqref{distapprox}
at height $\delta\lambda/2$ implies
\[
 \lim_{j\to\infty}\limsup_{\lambda\to0^+}
 \frac{\lambda}{\log(1/\lambda)}|\{E_j>\delta\lambda\}|=0 .
\]
For $0<\delta<1$ we have
\[
 \begin{aligned}
 D_{\Omega_j,f_j}((1+\delta)\lambda)-|\{E_j>\delta\lambda\}|
      &\le \Dlevel(\lambda)\\
      &\le D_{\Omega_j,f_j}((1-\delta)\lambda)
                         +|\{E_j>\delta\lambda\}|.
 \end{aligned}
\]
At a fixed multiple $c\lambda$ of the level, the normalized
smooth limit acquires the factor $1/c$. Use first the smooth
formula, then let $j\to\infty$, using $\Omega_j\to\Omega$ in
$L^1(d\sigma)$ and $M_{f_j}\to M_f$. Letting $\delta\to0^+$
proves \eqref{exact}.

\begin{proof}[Conclusion of the proof of Theorem~\ref{limit}]
Take $f\in C_c^\infty$ nonnegative with $\int f=1$.
For any nonzero $\Omega$ under consideration, \eqref{exact}
gives $\lambda\Dlevel(\lambda)\to\infty$ as $\lambda\to0^+$.
In particular this single input has output outside weak $L^1$.
If $\Psi(u)=o(u\log u)$ and $A>0$ is fixed, then
\[
 \frac{\lambda}{\log(1/\lambda)}
 \int\Psi(A|f|/\lambda)
 \le |\operatorname{supp}f|\,
 \frac{\lambda\Psi(A\|f\|_\infty/\lambda)}{\log(1/\lambda)}
 \longrightarrow 0 .
\]
This contradicts the positive limit in \eqref{exact}.
\end{proof}

\subsection*{A direct obstruction for integrable kernels}
There is also a short argument for the failure of weak type $(1,1)$
which is independent of Theorem~\ref{endpoint}. It applies to
every nonzero $\Omega\in L^1(\PP)$. Let $f_\epsilon$ be a
nonnegative smooth approximate identity of integral one supported
in $\epsilon\BB_n\times\epsilon\BB_m$, obtained by isotropic
dilation of a fixed test function. The function
$K(u,v)=\Omega(u',v')|u|^{1-n}|v|^{1-m}$ is locally integrable.
Keeping just $t>|x|+\epsilon$, $s>|y|+\epsilon$ in \eqref{mudef},
we obtain at almost every point off the axes
\[
 \liminf_{\epsilon\to0^+}\mu_\Omega f_\epsilon(x,y)
 \ge\lim_{\epsilon\to0^+}
 \frac{|K*f_\epsilon(x,y)|}{2(|x|+\epsilon)(|y|+\epsilon)}
 =\frac{|\Omega(x',y')|}{2|x|^n|y|^m}.
\]
Every positive level set of the last function has infinite measure.
Indeed, for a positive measure set of angles one has $|\Omega|>c$
for some $c>0$, and $\int_0^\infty dr/r=\infty$ after integrating
in the other radius. Fatou's lemma for the strict level sets
contradicts a uniform weak $(1,1)$ estimate for the $f_\epsilon$.

\section{Optimal angular integrability}\label{angsec}
The proof of Theorem~\ref{angularsharp} uses test functions of
modulus at most one. Concentration near two equators makes the
averages of a plane wave large over a rectangle in the logarithms
of the two radii. We choose the widths so that a single kernel
has this property at arbitrarily large scales.

\subsection{The angular functions}
A belt of width $e^{-N}$ leaves the phase of a plane wave
nearly constant over a range of radii of logarithmic length
comparable to $N$. With a belt in each variable the square root
of the resulting logarithmic area is again comparable to $N$.
A coefficient $a_j$ at width $e^{-N_j}$ can therefore produce
a lower bound of order $a_jN_j$. We prescribe $a_jN_j=j$
and then choose $N_j$ large enough to make the $\Psi$ integral
summable.

For $d\in\{n,m\}$ the first coordinate of a uniformly distributed
point on $\sph^{d-1}$ has density
\[
 \rho_d(u)=c_d(1-u^2)^{(d-3)/2}\ii_{\{|u|<1\}},
\]
by spherical coordinates, where $c_d$ makes the integral one.
This density is bounded above and below by positive dimensional
constants on $[-1/2,1/2]$, including when $d=2$.

Let $\Psi$ be as in Theorem~\ref{angularsharp}. Choose a sequence
of positive numbers $N_j$, $j\ge1$, with $N_1$ sufficiently large,
$N_j\ge4^j$, $N_{j+1}\ge4N_j$, and
\begin{equation}\label{chooseN}
 \frac{\Psi(e^{3N_j})}{e^{3N_j}}\le 2^{-j}N_j/j .
\end{equation}
This is possible recursively since
$\Psi(e^{3N})/(Ne^{3N})\to0$. Put
$\delta_j=e^{-N_j}$, $a_j=j/N_j$ and
\[
 p_{j,d}=\sigma_d\{|\theta_1|\le\delta_j\},\qquad
 g_{j,d}(\theta)=\frac{\ii_{\{|\theta_1|\le\delta_j\}}}{p_{j,d}}-1 .
\]
Then $p_{j,d}\asymp_d\delta_j$, $\int g_{j,d}\,d\sigma_d=0$,
and $\|g_{j,d}\|_1\le2$. Set
\[
 G_j(\theta,\phi)=g_{j,n}(\theta)g_{j,m}(\phi),\qquad
 \Omega=\Omega_\Psi=\sum_{j\ge1} a_j G_j .
\]
Since $\sum_j a_j\le\sum_j j4^{-j}=4/9$, the series converges
absolutely almost everywhere and in $L^1(d\sigma)$. Fubini gives
\eqref{can}. Also $\|G_j\|_\infty\le C_{n,m}e^{2N_j}\le e^{3N_j}$
for our choice of $N_1$.

Using \eqref{chooseN}, convexity with the unused weight assigned
to zero, and the monotonicity of $\Psi(t)/t$, we have
\[
 \int\Psi(|\Omega|)\,d\sigma
 \le\sum_j a_j\int\Psi(|G_j|)\,d\sigma
 \le4\sum_j a_j\frac{\Psi(e^{3N_j})}{e^{3N_j}}
 \le4\sum_j 2^{-j}.
\]
For $0\le\alpha<1$ the same convexity argument yields
\[
 \int |\Omega|\log^\alpha(e+|\Omega|)\,d\sigma
 \lesssim_\alpha\sum_j a_j N_j^\alpha
 \le\sum_j j\,4^{-j(1-\alpha)}<\infty.
\]

For completeness, on the disjoint sets
\[
 E_j=\{(\theta,\phi):
 \delta_j/2<|\theta_1|<\delta_j,\quad
 \delta_j/2<|\phi_1|<\delta_j\}
\]
all $G_i$ are nonnegative. Both coordinates belong to their
respective belts if $i\le j$ and both lie outside if $i>j$.
Thus $\Omega\ge c a_j\delta_j^{-2}$ on $E_j$.
Since $\sigma(E_j)\asymp\delta_j^2$ and
$\log(a_j\delta_j^{-2})=2N_j+\log j-\log N_j\sim2N_j$,
\[
 \int_{E_j}\Phi(|\Omega|)\,d\sigma\gtrsim a_j N_j=j
\]
for all large $j$. Thus $\Omega\notin L\log L$, proving
\textup{(i)}--\textup{(iii)} for the same kernel $\Omega_\Psi$.
Its construction through \eqref{chooseN} is independent of
$\alpha$ and of the constants $C,A$ in \textup{(iv)}.

\subsection{A test on a rectangle of radii}
Define $\sinc v=\sin(v)/v$ for $v\ne0$ and $\sinc 0=1$.
Evenness in the first coordinate gives the real-valued function
\[
 b_{i,d}(t)=\int_{\sph^{d-1}}g_{i,d}(\theta)
                \int_0^1 e^{-itw\theta_1}\,dw\,d\sigma_d(\theta)
 =\int_{\sph^{d-1}}g_{i,d}(\theta)\sinc(t\theta_1)\,d\sigma_d(\theta).
\]
It is the difference between the mean of $\sinc(t\theta_1)$
over the belt and its mean over the whole sphere. For $t\ge2$,
\begin{equation}\label{sincbound}
 \int_{-1}^1|\sinc(tu)|\rho_d(u)\,du
      \lesssim_d\frac{1+\log t}{t}.
\end{equation}
On $|u|\le1/2$ integrate $\min(1,1/(t|u|))$ against a bounded
density. On $|u|>1/2$ use $2/t$ and the total mass of the density.

The radius interval must separate the $j$th belt from every
wider belt. We choose its lower endpoint well above the inverse
widths of the earlier belts, and its upper endpoint well below
the inverse width of the $j$th belt. The earlier terms then
have small absolute value, while the $j$th and all subsequent
terms have the same sign.

Put $I_j=[e^{N_j/2},e^{3N_j/4}]$. If $t\in I_j$ and $i\ge j$,
then $t\delta_i\le e^{-N_j/4}$. The belt mean tends uniformly to
one, while the full mean tends to zero by \eqref{sincbound}.
Thus $b_{i,d}(t)\ge1/2$ for every sufficiently large $j$,
uniformly in $i\ge j$, $t\in I_j$ and $d\in\{n,m\}$.
If $i<j$, then $N_i\le N_j/4$ and \eqref{sincbound} gives
\[
 |b_{i,d}(t)|\lesssim_d e^{N_i}\frac{1+\log t}{t}
             \lesssim_d N_j e^{-N_j/4}.
\]
It follows that uniformly for $(t,s)\in I_j^2$,
\begin{equation}\label{planelow}
 \sum_i a_i b_{i,n}(t)b_{i,m}(s)
 \ge \tfrac14 a_j-C_{n,m}N_j^2 e^{-N_j/2}
 \ge \tfrac18 a_j
\end{equation}
for all large $j$.

To test the global distribution inequality we localize the
plane wave on a product of balls large enough to preserve its averages for
all radii in $I_j$. The region on which this works occupies a
fixed proportion of the support. Both sides of the proposed
inequality thus contain the same volume factor.

\begin{proof}[Conclusion of the proof of Theorem~\ref{angularsharp}]
Let $R_j=e^{3N_j/4}$. For $d=n,m$ choose $0\le\chi_d\le1$
smooth, equal to one on $2\BB_d$ and supported in $3\BB_d$.
Set
\[
 f_j(x,y)=e^{i(x_1+y_1)}\chi_n(x/R_j)\chi_m(y/R_j).
\]
For $(x,y)\in R_j\BB_n\times R_j\BB_m$ and $(t,s)\in I_j^2$,
both cutoffs are one throughout the integration in \eqref{Fdef}.
Polar coordinates and absolute convergence give
\[
 F^\Omega_{t,s}f_j(x,y)=
 \area e^{i(x_1+y_1)}\sum_i a_i b_{i,n}(t)b_{i,m}(s).
\]
Since $\int_{I_j}dt/t=N_j/4$, the square norm over $I_j^2$
and \eqref{planelow} give
\[
 \mu_\Omega f_j(x,y)\ge\frac{\area}{32}a_jN_j
                      =\frac{\area}{32}j .
\]
Fix $C,A>0$ and put $\lambda_j=\area j/64$. Once $\lambda_j>A$,
the bound $|f_j|\le1$ gives
\[
 C\int_{\R^{n+m}}\Phi(A|f_j|/\lambda_j)
 =\frac{CA}{\lambda_j}\|f_j\|_1
 \lesssim_{n,m}\frac{CA}{j}R_j^{n+m},
 \qquad D_{\Omega,f_j}(\lambda_j)\gtrsim_{n,m}R_j^{n+m}.
\]
Thus \eqref{weaker} holds for all sufficiently large $j$, proving
\textup{(iv)} for the kernel in \textup{(i)}--\textup{(iii)}.
A bound for real inputs would imply the complex bound by testing
the real and imaginary parts at half the level.
\end{proof}

\section*{Declaration of AI use}
\noindent
The authors used ChatGPT (OpenAI) to help develop and check parts of
the proofs, perform calculations, edit the text, and prepare the
\LaTeX{} source. They take full responsibility for the manuscript.

\section*{Acknowledgments}
\noindent
J.~Chen and D.~Fan were supported in part by the National Key R\&D
Program of China (Grant No.~2022YFA1005703) and the National Natural
Science Foundation of China (Grant No.~12571109). D.~Fan was also
supported by the National Natural Science Foundation of China
(Grant No.~12371105).

\end{document}